\documentclass[11pt,longbibliography]{article}

\usepackage[utf8]{inputenc} 
\usepackage[T1]{fontenc}

\usepackage{graphicx}
\usepackage{amsmath}
\usepackage{amsfonts}
\usepackage{mathrsfs}           
\usepackage{amsthm}
\usepackage{amssymb}
\usepackage{color}
\usepackage{enumerate}
\usepackage{comment}
\usepackage{bbold} 

\usepackage[a4paper, margin=2.7cm]{geometry}

\usepackage[colorlinks=true,linkcolor=blue,citecolor=blue,urlcolor=blue,breaklinks]{hyperref}

\usepackage{bbm}

\usepackage{breakurl}
\usepackage{url}

\def\C{\mathbb{C}}
\def\N{\mathbb{N}}
\def\R{\mathbb{R}}

\def\d{\,\mathrm{d}}

\newtheorem{thm}{Theorem}[section]
\newtheorem{cor}[thm]{Corollary}
\newtheorem{lem}[thm]{Lemma}
\newtheorem{prp}[thm]{Proposition}

\theoremstyle{definition}
\newtheorem{dfn}[thm]{Definition}
\theoremstyle{remark}
\newtheorem{rem}[thm]{Remark}
\theoremstyle{example}
\newtheorem{ex}[thm]{Example}

\title{Ultracontractivity without positivity for heat semigroups with 
non-local Robin boundary conditions}

\author{Christoph Schwerdt$^1$}
\date{
	$^1$ Institute of Mathematics, University of Rostock,\\
	Ulmenstra\ss e 69, 18 057 Rostock, Germany \\
	\textit{E-mail address}: \texttt{\href{mailto:christoph.schwerdt@uni-rostock.de}{christoph.schwerdt@uni-rostock.de}}\\
	\ \\
	\today
}

\begin{document}

\maketitle

\begin{abstract}
We establish ultracontractivity of heat semigroups associated with
uniformly elliptic operators subject to non-local Robin boundary
conditions on bounded Lipschitz domains $\Omega \subset \R^{d}$,
$d \in \N$, without assuming positivity of the semigroup.
For the boundary operator $B \in \mathcal{L}(\mathrm{L}^2(\partial\Omega))$,
we impose a one-sided domination condition. More precisely, we assume
that there exists a positive operator
$C \in \mathcal{L}(\mathrm{L}^2(\partial\Omega))$ such that
$$
|Bu| \leq C|u| \quad \text{for all } u \in \mathrm{L}^2(\partial\Omega),  
\qquad C\mathbf{1} \in \mathrm{L}^\infty(\partial\Omega).
$$
This condition is strictly weaker than the previously imposed
requirement that $B$ act boundedly on both $\mathrm{L}^1(\partial\Omega)$
and $\mathrm{L}^\infty(\partial\Omega)$. In particular, we recover
the classical short-time bound of order $t^{-d/4}$ from
$\mathrm{L}^2(\Omega)$ to $\mathrm{L}^\infty(\Omega)$ without
requiring $\mathrm{L}^1(\partial\Omega)$-boundedness of $B$.
The key ingredient of our proof is the construction of a positive
eigenfunction $\phi$ of the elliptic operator associated with the
boundary operator $-C$ satisfying
$$
0 < \delta \leq \phi \leq M
$$
almost everywhere in $\Omega$. This result is of independent interest.
The upper bound is established by adapting the classical Moser
iteration to non-local Robin boundary conditions, while the lower
bound follows from a comparison with the Neumann semigroup.
Semigroup domination, duality and Nash's inequality then yield
the desired ultracontractivity.
\end{abstract}

\medskip



\tableofcontents

\section{Introduction}

\subsection{Main results and outline of the paper}

Ultracontractivity is a fundamental regularising property of heat semigroups. In the presence of 
positivity, it can often be derived from form inequalities, domination arguments or estimates for 
the associated heat kernel. For elliptic operators with non-local boundary conditions, however, the 
corresponding semigroup need not be positive. This prevents a direct application of many 
standard methods for positive heat semigroups. The purpose of this article is to show that 
ultracontractivity can nevertheless be obtained from a suitable one-sided domination condition 
on the boundary operator.\\
\ \\
Let $\Omega \subset \R^{d}$ be a bounded Lipschitz domain and let 
$A \colon \Omega \to \R^{d \times d}$ be bounded, measurable and uniformly elliptic for $d \in \N$. 
We consider the heat equation
$$
\frac{\partial u}{\partial t}-\operatorname{div}(A\nabla u)=0
$$
in $(0,\infty) \times \Omega$ subject to the non-local Robin boundary condition
$$
\nu \cdot A\nabla u + Bu = 0
$$
on $(0,\infty) \times \partial\Omega$. Here, $\nu$ denotes the outer unit normal and
$B \in \mathcal{L}\left( \mathrm{L}^2(\partial\Omega) \right)$. The corresponding elliptic operator $L(A,B)$ is defined 
by a sesquilinear form on $H^1(\Omega)$ such that $-L(A,B)$ generates a $C_0$-semigroup
$\left( \mathrm{e}^{-tL(A,B)} \right)_{t\geq0}$ on $\mathrm{L}^2(\Omega)$. 
If $B$ is a multiplication operator, this setting includes classical local 
Robin boundary conditions where
ultracontractivity and Gaussian heat kernel estimates have been extensively studied, see for instance
\cite{terElstWong2020,LarsonFrank2025}. In the present article, we focus on non-local Robin boundary
conditions. Our aim is to identify sufficient conditions on
the boundary operator $B$ under which the semigroup
$\left( \mathrm{e}^{-tL(A,B)} \right)_{t \geq 0}$
is ultracontractive, that is,
$$
\mathrm{e}^{-tL(A,B)} \in \mathcal{L}\left( \mathrm{L}^2(\Omega),\mathrm{L}^\infty(\Omega) \right)
$$
for every $t > 0$. Glück and Mui \cite[Theorem 3.2]{Glueck_Mui_2026} established ultracontractivity
under the assumption that $B$ acts boundedly on both $\mathrm{L}^{1}( \partial\Omega )$ and 
$\mathrm{L}^{\infty}( \partial\Omega )$.
The main contribution of the present article, Theorem \ref{Main_result}, is to remove the 
$\mathrm{L}^{1}(\partial\Omega)$-boundedness assumption on $B$. Instead, we assume that there 
exists a positive operator $C\in\mathcal{L}\bigl( \mathrm{L}^2(\partial\Omega) \bigr)$ such that
$$
\begin{aligned}
    \text{i)}\quad
    & |Bu| \leq C|u| \text{ for every } u \in \mathrm{L}^2(\partial\Omega), \\[0.5em]
    \text{ii)}\quad
    & C\mathbf{1} \in \mathrm{L}^{\infty}(\partial\Omega)
\end{aligned}
$$
where $\bf{1}$ denotes the constant function with value $1$ on $\partial\Omega$.
This condition implies that $B$ acts boundedly on $\mathrm{L}^{\infty}(\partial\Omega)$, but it does not imply 
boundedness on $\mathrm{L}^1(\partial\Omega)$. We prove in Section \ref{section_main_theorems} that every boundary 
operator satisfying the assumptions used in \cite[Theorem 3.2]{Glueck_Mui_2026} also satisfies our domination 
condition, while the converse fails. Thus, the class of boundary operators considered here is strictly larger.\\
\ \\
The key idea of our proof is to establish ultracontractivity of
the original semigroup by means of a dominating positive semigroup.
More precisely, our assumptions on $B$ and $C$ imply that
$$
\left| \mathrm{e}^{-tL(A,B)} u \right| \leq \mathrm{e}^{-tL(A,-C)} |u|
$$
for every $u \in \mathrm{L}^2(\Omega)$ and every $t > 0$. In order to derive an $\mathrm{L}^\infty(\Omega)$-bound 
for the dominating semigroup, we construct a positive eigenfunction
$\phi$ of $L(A,-C)$ satisfying
$$
0 < \delta \leq \phi \leq M
$$
almost everywhere in $\Omega$ for some constants $\delta,M > 0$.
The existence of such an eigenfunction is of interest in its own right and is established in Section \ref{bounded_Eigenfunction}. 
To obtain the upper bound for $\phi$, we adapt the classical Moser iteration to the setting
of non-local Robin boundary conditions. The lower bound follows from a comparison with the Neumann semigroup.
The resulting $\mathrm{L}^\infty(\Omega)$-bound for the dominating
semigroup carries over to the original semigroup by domination. A combination of duality arguments and 
Nash's inequality then yields the desired ultracontractivity.\\
\ \\
The article is organised as follows. In Section \ref{Preparations} we introduce the
forms and operators used throughout the article and establish the required semigroup domination.
Section \ref{section_main_theorems} contains the main theorem, an application to integral boundary operators
and a comparison to the existing result in \cite{Glueck_Mui_2026}. 
Section \ref{proof_main_theorem} proves the main theorem under the assumption that the positive eigenfunction 
of $L(A,-C)$ is bounded above and away from zero. Finally, Section \ref{bounded_Eigenfunction} constructs this 
eigenfunction $\phi$ and establishes the required two-sided bounds.

\subsection{Earlier work on non-local Robin problems}

Non-local Robin boundary conditions have been studied in various contexts, ranging from diffusion processes to 
elliptic and parabolic partial differential equations. Early examples can be found in Feller's work on one-dimensional 
diffusion processes \cite{Feller1954}. Further applications appeared in the spectral theory of Schrödinger operators
\cite{Schroeder1988, Schroeder1989}, reaction-diffusion equations \cite{GuidottiMerino1997} and models of heat conduction
\cite{GuidottiMerino2000}. In particular, Guidotti and Merino \cite{GuidottiMerino2000} demonstrated that non-local boundary
conditions may lead to a loss of positivity of the associated heat semigroup.
A general functional analytic treatment of non-local Robin boundary conditions was developed by Gesztesy and Mitrea
\cite{Gesztesy_Mitrea_2008, GesztesyMitrea2009}. Subsequent work with Nichols and Ouhabaz
\cite{GesztesyMitreaNichols2014, GesztesyMitreaNicholsOuhabaz2015}
investigated heat kernel bounds and Gaussian estimates for elliptic operators with Robin-type boundary conditions.
These results provide an important connection between non-local boundary operators and regularising properties
of the corresponding semigroups.
Another approach was developed by Arendt, Kunkel and Kunze \cite{ArendtKunkelKunze2018}, who studied diffusion equations
with non-local Robin boundary conditions using semigroup methods. Their analysis includes regularity properties,
contractivity and asymptotic behaviour. Related extensions to more general boundary operators and nonlinear equations
can be found in \cite{AitOussaidEtAl2021, VelezSantiago2011, VelezSantiagoWarma2010}.\\
\ \\
Much of this earlier work concerns boundary conditions for which the associated semigroups preserve positivity. However,
non-local Robin conditions may also produce semigroups that are not positive. This phenomenon has motivated investigations
of eventual positivity, including the abstract theory
developed by Daners, Glück and Kennedy \cite{DanersGlueckKennedy2016a, DanersGlueckKennedy2016b} and 
Daners and Glück \cite{DanersGlueck2018}.
More recently, Glück and Mui \cite{Glueck_Mui_2026} studied
heat equations with non-local Robin boundary conditions
without requiring positivity of the associated semigroup.
In particular, they established ultracontractivity under
the assumption that the boundary operator acts boundedly
on both $\mathrm{L}^1(\partial\Omega)$ and
$\mathrm{L}^\infty(\partial\Omega)$.
The present article continues this investigation by
replacing these two boundedness assumptions with a
one-sided domination condition. As shown in Section \ref{section_main_theorems},
this allows a strictly larger class of boundary operators
while retaining ultracontractivity of the corresponding
heat semigroup.

\section{Preliminaries}\label{Preparations}

\subsection{Setting and notation}\label{subsec:setting}

Throughout this article, all function spaces are considered over the
complex field unless explicitly stated otherwise. Let $\Omega \subset \R^{d}$ for $d \in \N$ 
be a bounded Lipschitz domain. As usual, a domain is understood to be a non-empty, open and connected set.
Inequalities between functions are understood pointwise almost
everywhere. In particular, $u \leq v$ means that $u$ and $v$ are
real-valued and that $u(x)\leq v(x)$ for almost every $x \in \Omega$.
A function $u$ is called positive if $u \geq 0$ almost everywhere in $\Omega$.
It is called strictly positive if $u > 0$ almost everywhere.
A linear operator $T$ on an $\mathrm{L}^{p}$-space is called positive if
$Tu \geq 0$ for every $u \geq 0$. We denote the constant function with
value $1$ by ${\bf1}$. Its underlying domain will always be
clear from the context. We write $\mathcal{L}(X,Y)$ for the space of bounded linear operators
from $X$ to $Y$ and $\mathcal{L}(X)=\mathcal{L}(X,X)$. Furthermore,
$\gamma \colon \ H^1(\Omega) \ \to \ \mathrm{L}^{2}(\partial\Omega)$
denotes the trace operator.\\
\ \\
Let $A \colon \Omega \to \R^{d \times d}$ be
a matrix-valued function whose coefficients $a_{ij} \colon \Omega \to \R$ are bounded and measurable functions. 
We further assume that $A$ is uniformly elliptic on $\Omega$, that is
\begin{equation}\label{dfn_A}
\exists \alpha > 0 \ \forall \xi \in \C^{d} \ : \ \Re \left(  \left( A(x) \xi \right)^{T} \overline{\xi} \right) 
\geq \alpha \left| \xi \right|^{2}. 
\end{equation}
for almost every $x \in \Omega$. The boundary condition is described by  
$B \in \mathcal{L} \left( \mathrm{L}^{2}\left( \partial \Omega \right) \right)$.
Furthermore, let $C \in \mathcal{L} \left( \mathrm{L}^{2}( \partial \Omega ) \right)$ be a positive operator 
satisfying:
$$
\begin{aligned}
    \text{i)}\quad
    & |Bu| \leq C|u| \text{ for every } u \in \mathrm{L}^2(\partial\Omega), \\[0.5em]
    \text{ii)}\quad
    & C\mathbf{1} \in \mathrm{L}^{\infty}(\partial\Omega).
\end{aligned}
$$

\subsection{The $C_{0}$-semigroup $\mathrm{e}^{-tL(A,B)}$} \label{form_a}

\begin{lem}\label{gamma}
For every $\varepsilon > 0$ there exists a constant $\beta(\varepsilon) > 0$ such that
$$
\| \gamma(u) \|_{\mathrm{L}^{2}(\partial \Omega)}^{2} \ \leq \ \varepsilon \| \nabla u \|_{\mathrm{L}^{2}(\Omega)^{d}}^{2}
+ \beta(\varepsilon) \| u \|_{\mathrm{L}^{2}(\Omega)}^{2}
$$
for every $u \in H^{1}(\Omega)$ where $\beta(\varepsilon) = \mathcal{O}(\varepsilon^{-1})$ for $\varepsilon \to 0^{+}$. 
Furthermore,  there exists a constant $k > 0$ independent of $u$ and $\varepsilon$ such that
$$
\| \gamma(u) \|_{\mathrm{L}^{2}(\partial \Omega)}^{2} \ \leq \ \varepsilon \| \nabla u \|_{\mathrm{L}^{2}(\Omega)^{d}}^{2}
+ k(1+ \varepsilon^{-1}) \| u \|_{\mathrm{L}^{2}(\Omega)}^{2}
$$
is true for every $\varepsilon > 0$ and any $u \in H^{1}(\Omega)$.
\end{lem} 

\begin{proof} 
The first assertion follows from \cite[Lemma 2.5]{Gesztesy_Mitrea_2008}. Since 
$\beta(\varepsilon)=O(\varepsilon^{-1})$ as
$\varepsilon \to 0^{+}$, there exist constants $c>0$ and $\varepsilon_{0}>0$ such that
$$
\beta(\varepsilon) \leq \frac{c}{\varepsilon}
$$ 
for every $0 < \varepsilon \leq \varepsilon_{0}$. Hence
$$
\| \gamma(u) \|_{\mathrm{L}^{2}(\partial \Omega)}^{2} \ \leq \ \varepsilon \| \nabla u \|_{\mathrm{L}^{2}(\Omega)^{d}}^{2}
+ c\varepsilon^{-1} \| u \|_{\mathrm{L}^{2}(\Omega)}^{2}
$$
for every $0 < \varepsilon \leq \varepsilon_{0}$. If $\varepsilon > \varepsilon_{0}$, then 
$$
\| \gamma(u) \|_{\mathrm{L}^{2}(\partial \Omega)}^{2}   \leq \varepsilon_{0} \| \nabla u \|_{\mathrm{L}^{2}(\Omega)^{d}}^{2}
+ \beta(\varepsilon_{0}) \| u \|_{\mathrm{L}^{2}(\Omega)}^{2} 
 < \varepsilon \| \nabla u \|_{\mathrm{L}^{2}(\Omega)^{d}}^{2}
+ \beta(\varepsilon_{0}) \| u \|_{\mathrm{L}^{2}(\Omega)}^{2}.
$$
Thus the second assertion holds for every $k \geq \beta(\varepsilon_{0}) + c$.
\end{proof}

\begin{cor}\label{Operator_B}
For every $\varepsilon > 0$ there exists a constant $\beta(\varepsilon) > 0$ such that
\begin{align*}
& \Re \int_{\Omega} \left( A \nabla u \right) \overline{\nabla u} \d x + 
\Re \int_{\partial \Omega} \left( B\gamma(u) \right) \overline{\gamma(u)} \d \sigma(x) \\
& \geq \ \left( \alpha - \varepsilon \| B \|_{\mathrm{L}^{2} \to \mathrm{L}^{2}} \right)  \| \nabla u \|_{\mathrm{L}^{2}(\Omega)^{d}}^{2}
- \beta(\varepsilon) \| B \|_{\mathrm{L}^{2} \to \mathrm{L}^{2}}   \| u \|_{\mathrm{L}^{2}(\Omega)}^{2} 
\end{align*}
is true for every $u \in H^{1}(\Omega)$.
\end{cor}

\begin{proof}
Let $\varepsilon > 0$. By Lemma \ref{gamma} we have
\begin{align*}
- \Re \int_{\partial \Omega} \left( B\gamma(u) \right) \overline{\gamma(u)} \d \sigma(x) & 
\leq \left| \int_{\partial \Omega} \left( B\gamma(u) \right) \overline{\gamma(u)} \d \sigma(x) \right| \leq 
\| B \|_{\mathrm{L}^{2} \to \mathrm{L}^{2}} \| \gamma(u) \|_{\mathrm{L}^{2}(\partial \Omega)}^{2} & \\
\ \\
& \leq \varepsilon \| B \|_{\mathrm{L}^{2} \to \mathrm{L}^{2}}  \| \nabla u \|_{\mathrm{L}^{2}(\Omega)^{d}}^{2}
+ \beta(\varepsilon) \| B \|_{\mathrm{L}^{2} \to \mathrm{L}^{2}}   \| u \|_{\mathrm{L}^{2}(\Omega)}^{2} &
\end{align*}
for every $u \in H^{1}(\Omega)$. On the other hand, the uniform ellipticity gives
$$
\Re \int_{\Omega} \left( A \nabla u \right) \overline{\nabla u} \d x \ \geq \ \alpha \| \nabla u \|_{\mathrm{L}^{2}(\Omega)^{d}}^{2}.
$$
Combining these two estimates proves the assertion.
\end{proof}
\ \\
For the specific choice of
$$
\varepsilon_{0} = \frac{\alpha}{2} (\| B \|_{\mathrm{L}^{2} \to \mathrm{L}^{2}} +1)^{-1}
$$ 
there exists a constant $\beta(\varepsilon_{0}) > 0$ in the sense of Corollary \ref{Operator_B}.
Choose $\lambda_{0}$ sufficiently large that 
\begin{equation}\label{def_lambda_0}
\lambda_{0} \geq \beta(\varepsilon_{0}) \| B \|_{\mathrm{L}^{2} \to \mathrm{L}^{2}}.
\end{equation}
We now define the corresponding sesquilinear forms in  $\mathrm{L}^{2}\left( \Omega \right)$.\\

\begin{dfn}
Define an auxiliary sesquilinear form $\tilde{a}(A, B)$ in $\mathrm{L}^{2}\left( \Omega \right)$ by
$$
\tilde{a}(A, B)(u,v) = \int_{\Omega} \left( A \nabla u \right) \overline{\nabla v} \d x + 
\int_{\partial \Omega} \left( B \gamma(u) \right) \overline{\gamma(v)} \d \sigma(x) + \lambda_{0} \int_{\Omega} u \overline{v} \d x
$$
for $u,v \in D \left( \tilde{a}(A, B) \right) = H^{1}\left( \Omega \right)$ and the form $a(A, B)$ by
\begin{equation}\label{form_a_B}
a(A, B)(u,v) = \int_{\Omega} \left( A \nabla u \right) \overline{\nabla v} \d x + 
\int_{\partial \Omega} \left( B \gamma(u) \right) \overline{\gamma(v)} \d \sigma(x)
\end{equation}
for $u,v \in D \left( a(A, B) \right) = D \left( \tilde{a}(A, B) \right)$.\\
\end{dfn}

\begin{rem} \label{a(B)_Nash}
The form $a(A,B)$ need not be accretive. In contrast,
Corollary \ref{Operator_B} and the choice of $\lambda_{0}$ imply that the
auxiliary form $\widetilde a(A,B)$ is accretive, since
\begin{equation}\label{tilde_a_accretive}
\Re \tilde{a}(A, B)(u,u) \geq  \frac{\alpha}{2} \| \nabla u \|_{\mathrm{L}^{2}(\Omega)^{d}}^{2} \geq 0
\end{equation}
for every $u \in D \left( \tilde{a}(A, B) \right)$. 
\end{rem}
\ \\
Let us show the continuity and closedness of the auxiliary form $\tilde{a}(A, B)$ next. We define the induced norm 
of $\tilde{a}(A, B)$ by
$$
\| u \|_{\tilde{a}(A, B)} = \left( \Re \tilde{a}(A, B)(u,u) +  \| u \|_{\mathrm{L}^{2}\left( \Omega \right)}^{2} \right)^{\frac{1}{2}}
$$
for $u \in D \left( \tilde{a}(A, B) \right)$. It follows from (\ref{tilde_a_accretive}) that
\begin{equation}\label{H1_inequ}
\| u \|_{\tilde{a}(A, B)} \ = \ \left( \Re \tilde{a}(A, B)(u,u) +  \| u \|_{\mathrm{L}^{2}\left( \Omega \right)}^{2} \right)^{\frac{1}{2}}
\ \geq \ \min \left( \frac{\alpha}{2}, 1 \right)^{1/2} \| u \|_{H^{1}(\Omega)}.
\end{equation}

\begin{lem}\label{form_properties}
The form $\tilde{a}(A, B)$ is continuous and closed.
\end{lem}

\begin{proof} \
\begin{enumerate}[i.)]
\item We first prove that $\tilde{a}(A, B)$ is continuous. Note that 
$\| u \|_{\mathrm{L}^{2}\left( \Omega \right)} \leq \| u \|_{\tilde{a}(A, B)}$
is true for every $u \in D \left( \tilde{a}(A, B) \right)$. For $u,v \in D \left( \tilde{a}(A, B) \right)$ we obtain
$$
\left| \tilde{a}(A, B)(u,v) \right| \leq \left| \langle A \nabla u, \nabla v \rangle_{\mathrm{L}^{2}\left( \Omega \right)^{d}}  \right|
+ \left| \langle B \gamma(u), \gamma(v) \rangle_{\mathrm{L}^{2}\left( \partial \Omega \right)} \right| 
+ \lambda_{0} \left| \langle u, v \rangle \right|. 
$$
For the principal part, we have
\begin{align*}
\left| \langle A \nabla u, \nabla v \rangle_{\mathrm{L}^{2}\left( \Omega \right)^{d}}  \right| 
& \leq \max_{l,k} \left\| a_{l,k} \right\|_{\mathrm{L}^{\infty}\left( \Omega \right)}  \sum_{l=1}^{d} \sum_{k=1}^{d}
\left\| u \right\|_{H^{1}\left( \Omega \right)} \left\| v \right\|_{H^{1}\left( \Omega \right)}  & \\
& \leq d^{2}  \left\| A \right\|_{\mathrm{L}^{\infty}\left( \Omega \right)^{d \times d}} 
\left\| u \right\|_{H^{1}\left( \Omega \right)} \left\| v \right\|_{H^{1}\left( \Omega \right)}.  & 
\end{align*}
Consequently,
\begin{align*}
\left| \tilde{a}(A, B)(u,v) \right| & \leq \left| \langle A \nabla u, \nabla v \rangle_{\mathrm{L}^{2}\left( \Omega \right)^{d}}  \right|
+ \left| \langle B \gamma(u), \gamma(v) \rangle_{\mathrm{L}^{2}\left( \partial \Omega \right)} \right| 
+ \lambda_{0} \left| \langle u, v \rangle \right| & \\
\ \\
& \leq d^{2} \left\| A \right\|_{\mathrm{L}^{\infty}\left( \Omega \right)^{d \times d}}  
\left\| u \right\|_{H^{1}\left( \Omega \right)} \left\| v \right\|_{H^{1}\left( \Omega \right)} 
+ \| B \|_{\mathrm{L}^{2} \to \mathrm{L}^{2}} \ 
\| \gamma (u) \|_{\mathrm{L}^{2}\left( \partial \Omega \right)} \ 
\| \gamma (v) \|_{\mathrm{L}^{2}\left( \partial \Omega \right)} & \\
& + \lambda_{0}  \| u \|_{\mathrm{L}^{2}\left( \Omega \right)} \| v \|_{\mathrm{L}^{2}\left( \Omega \right)} & \\
\ \\
& \leq \left( \ d^{2} \ \| A \|_{\mathrm{L}^{\infty}(\Omega)^{d \times d}}  +   \| B \|_{\mathrm{L}^{2} \to \mathrm{L}^{2}} \ 
\| \gamma \|_{H^{1} \to \mathrm{L}^{2}}^{2} \ \right) 
\| u \|_{H^{1}\left( \Omega \right)} \| v \|_{H^{1}\left( \Omega \right)} & \\
& + \lambda_{0}  \| u \|_{\mathrm{L}^{2}\left( \Omega \right)} \| v \|_{\mathrm{L}^{2}\left( \Omega \right)} & \\
\ \\
& \leq K \| u \|_{\tilde{a}(A, B)} \| v \|_{\tilde{a}(A, B)} & 
\end{align*}
by \eqref{H1_inequ} for a sufficiently large constant $K > 0$ independent of $u$ and $v$.
\item We now prove that $\tilde{a}(A, B)$ is closed. Let $(u_{n}) \subset D \left( \tilde{a}(A, B) \right)$ be a  
Cauchy sequence with respect to  $\| \cdot \|_{\tilde{a}(A, B)}$. 
By $( \ref{H1_inequ} )$, $(u_{n})$ is Cauchy in $H^{1}(\Omega)$. Hence there exists 
$u \in H^{1}(\Omega)$ such that $u_{n} \to u$ in $H^{1}(\Omega)$. Using i) we obtain
$$
\| u_{n} -u \|_{\tilde{a}(A,B)}^{2} \leq | \tilde{a}(A,B)(u_{n}-u,u_{n} -u) | +\|u_n-u\|_{L^{2}(\Omega)}^{2}
\leq K^{\prime} \|u_{n} - u\|_{H^{1}(\Omega)}^{2} \to 0.
$$
Thus $\tilde{a}(A,B)$ is closed.
\end{enumerate}
\end{proof}

\begin{cor}\label{C^1_core}
The subspace $C^{1} \left( \overline{\Omega} \right)$ is dense in $D \left( \tilde{a}(A, B) \right)$ 
with respect to $\| \cdot \|_{\tilde{a}(A, B)}$. 
\end{cor}

\begin{proof}
The space $C^{1}(\overline\Omega)$ is dense in $H^{1}(\Omega)$. Moreover, the estimate
$$
\left| \tilde{a}(A, B)(u,v) \right|  \leq 
K \| u \|_{H^{1}\left( \Omega \right)} \| v \|_{H^{1}\left( \Omega \right)} 
+ \lambda_{0}  \| u \|_{\mathrm{L}^{2}\left( \Omega \right)} \| v \|_{\mathrm{L}^{2}\left( \Omega \right)}
$$
shows that convergence in $H^{1}(\Omega)$ implies convergence with
respect to $\|\cdot\|_{\tilde{a}(A,B)}$.
\end{proof}

\begin{dfn}
The operator $\tilde{L}(A, B)$ associated with $\tilde{a}(A, B)$ is defined by
$$
D ( \tilde{L}(A, B) ) = 
\left\{ u \in D \left( \tilde{a}(A, B) \right) | \exists v \in \mathrm{L}^{2}\left( \Omega \right) 
\forall \varphi \in D \left( \tilde{a}(A, B) \right) : 
\tilde{a}(A, B) (u, \varphi) = \langle v, \varphi \rangle_{\mathrm{L}^{2}\left( \Omega \right)} \right\}  
$$
and, for $u \in D ( \tilde{L}(A, B) )$, set $\tilde{L}(A, B)u = v$.
\end{dfn}

Then $-\tilde{L}(A,B)$ generates a $C_{0}$-semigroup of contractions
$( \mathrm{e}^{-t\tilde{L}(A, B)} )_{t \geq 0}$ on $\mathrm{L}^{2}\left( \Omega \right)$, 
since $\tilde{a}(A,B)$ is densely defined, accretive,
continuous and closed. Let us focus on $a(A, B)$ next.

\begin{prp}\label{Semigroup_adjustment}
Define the operator 
$L(A, B) = \tilde{L}(A, B) - \lambda_{0}$ in $\mathrm{L}^{2}\left( \Omega \right)$ on the domain 
$D \left( L(A, B) \right) = D ( \tilde{L}(A, B) )$. Then $L(A, B)$ satisfies the following properties:
\begin{enumerate}[i.)]
\item $L(A, B)$ is associated with the form $a(A, B)$, i.e.
$$
a(A, B)(u, \varphi) =  \langle L(A, B)u, \varphi \rangle_{\mathrm{L}^{2}\left( \Omega \right)}
$$
holds for every $u \in D ( L(A, B) )$ and every $\varphi \in D \left( a(A, B) \right)$.
\item $-L(A, B)$ generates the $C_{0}$-semigroup 
$\mathrm{e}^{t\lambda_{0}}\mathrm{e}^{-t\tilde{L}(A, B)}$
on $\mathrm{L}^{2}\left( \Omega \right)$. We write $\mathrm{e}^{-tL(A, B)}$ for 
$\mathrm{e}^{t\lambda_{0}}\mathrm{e}^{-t\tilde{L}(A, B)}$ at every time $t \geq 0$.
\end{enumerate}
\end{prp} 

Both assertions follow directly from the definitions. Therefore, we omit the proof.

\subsection{Domination of $\mathrm{e}^{-tL(A, B)}$}

Remember that the only purpose of an auxiliary shift constant $\lambda_{B} \geq 0$ 
is to guarantee the accretivity of $\tilde{a}(A,B)$ for a general boundary operator 
$B \in \mathcal{L} (\mathrm{L}^{2}(\partial \Omega))$.
In the following argumentation we deal with the forms $\tilde{a}(A,B)$ and $\tilde{a}(A,-C)$. 
We choose a common shift $\lambda \geq \lambda_{B}+\lambda_{C}$ such that both 
auxiliary forms are accretive.

\begin{lem}\label{inequ_semigroup_B}
The auxiliary semigroup $\mathrm{e}^{-t\tilde{L}(A, B)}$ is dominated by 
$\mathrm{e}^{-t\tilde{L}(A,-C)}$, i.e.
$$
\left| \mathrm{e}^{-t\tilde{L}(A, B)}u \right| \ \leq \ \mathrm{e}^{-t\tilde{L}(A,-C)} \left| u \right|
$$ 
holds pointwise almost everywhere in $\Omega$ for every $u \in   \mathrm{L}^{2}( \Omega )$. 
Consequently,
$$
\left| \mathrm{e}^{-tL(A, B)}u \right| \ \leq \ \mathrm{e}^{-tL(A,-C)} \left| u \right|.
$$
\end{lem}

\begin{proof}
We apply Ouhabaz's domination criterion \cite[Theorem 2.21]{Ouhabaz05}. 
We first show that the semigroup $( \mathrm{e}^{-t\tilde{L}(A,-C)} )_{t \geq 0}$ is positive.
\begin{enumerate}[i)]
\item Let $u \in C^{1}( \overline{\Omega} )$. We identify $\gamma(u)$ with the restriction of $u$ to $\partial \Omega$.
Since $\nabla(\Re u)^{+}$ and $\nabla(\Re u)^{-}$ have disjoint supports, we have 
$$
\tilde{a}(A,-C) \left(  (\Re u)^{+},  (\Re u)^{-} \right) = - \int_{\partial \Omega} C (\Re u)^{+} \ (\Re u)^{-} \d \sigma(x)
 = - \int_{\partial \Omega} \underbrace{C (\Re u)^{+}}_{\geq 0} \ \underbrace{(\Re u)^{-}}_{\geq 0} \d \sigma(x) \leq 0. 
$$
By \cite[Theorem 2.6]{Ouhabaz05} every $\mathrm{e}^{-t\tilde{L}(A,-C)}$ is positive since 
$C^{1}( \overline{\Omega} )$ is a core of $\tilde{a}(A,-C)$. 

\item Notice that $H^{1}(\Omega)$ is an ideal in itself by \cite[Proposition 2.20]{Ouhabaz05} since
$\mathrm{e}^{-t\tilde{L}(A,-C)}$ are positive. Next let $u,v \in H^{1}(\Omega)$ be such that $u\overline{v} \geq 0$. 
We claim that
$$
\tilde{a}(A,-C)(|u|, |v|) \ \leq \ \Re \tilde{a}(A, B)(u, v).
$$
Since the trace operator commutes with the modulus, we have
$\gamma(|u|)=|\gamma(u)|$.
For the boundary terms, we obtain
$$
- \Re \langle B\gamma(u), \gamma(v) \rangle_{\mathrm{L}^{2}( \partial \Omega )} 
\leq \langle \left| B\gamma(u) \right|, |\gamma(v)| \rangle_{\mathrm{L}^{2}( \partial \Omega )}
\leq \langle C \left| \gamma(u) \right|, |\gamma(v)| \rangle_{\mathrm{L}^{2}( \partial \Omega )} 
$$
which implies
$\langle -C \left| \gamma(u) \right|, \left| \gamma(v) \right|  \rangle_{\mathrm{L}^{2}( \partial \Omega )} 
\leq \Re \langle B \gamma(u), \gamma(v) \rangle_{\mathrm{L}^{2}( \partial \Omega )}$. 
It remains to compare the remaining parts of the forms. Notice that $\mathrm{e}^{-t\tilde{L}(A, 0)}$ are positive,
which implies
$$
\left| \mathrm{e}^{-t\tilde{L}(A, 0)}w \right| \leq \mathrm{e}^{-t\tilde{L}(A, 0)} \left| w \right|
$$
for every $w \in \mathrm{L}^{2}(\Omega)$. Theorem 2.21 in \cite{Ouhabaz05} yields
$$
\tilde{a}(A, 0)(|u|, |v|) \ \leq \ \Re \tilde{a}(A, 0)(u, v).
$$
Combining these estimates, we obtain
$$
\tilde{a}(A, -C)(|u|, |v|) \ \leq \ \Re \tilde{a}(A, B)(u, v)
$$
and a second application of \cite[Theorem 2.21]{Ouhabaz05} proves the assertion.
\end{enumerate}
\end{proof}

\section{Main theorem}\label{section_main_theorems}

For the following theorem, we impose the assumptions of Subsection \ref{subsec:setting}.

\begin{thm}\label{Main_result}
The semigroup $(\mathrm{e}^{-tL(A, B)})_{t \geq 0}$ is ultracontractive. More precisely, there exist constants 
$K>0$ and $\lambda > 0$ such that
$$ 
\left\| \mathrm{e}^{-tL(A, B)} u \right\|_{\mathrm{L}^{\infty} \left( \Omega \right) } \ \leq \ 
K t^{-\frac{d}{4}} \ \exp\left(t (\lambda + \frac{\alpha}{2}) \right) \
\left\| u \right\|_{\mathrm{L}^{2} \left( \Omega \right)}
$$
for every $t > 0$ and every $u \in \mathrm{L}^{2}\left( \Omega \right)$.\\
\end{thm}

For boundary operators given by integral kernels, the domination
condition in Subsection \ref{subsec:setting} can be verified by
a simple condition on the kernel.

\begin{cor}\label{Main_cor}
Let $B$ be defined as
$$
Bu (x) \ = \ \int_{\partial \Omega} k(x,y) u(y) \d \sigma(y)
$$
for $u \in \mathrm{L}^{2}\left( \partial \Omega \right)$ and 
$k \in \mathrm{L}^{2} \left( \partial \Omega \times \partial \Omega \right)$ satisfying
$\int_{\partial \Omega} |k(\cdot, y)| \d \sigma(y) \in \mathrm{L}^{\infty}(\partial \Omega)$.
Then $(\mathrm{e}^{-tL(A, B)})_{t \geq 0}$ is ultracontractive.
\end{cor}

\begin{proof}
Define the positive operator $C$ by
$$
(Cu)(x) \ = \ \int_{\partial \Omega} |k(x,y)| u(y) \d \sigma(y)
$$ 
for $u \in \mathrm{L}^{2}\left( \partial \Omega \right)$. Since 
$k \in \mathrm{L}^{2} \left( \partial \Omega \times \partial \Omega \right)$,
$C$ is bounded on $\mathrm{L}^{2}(\partial \Omega)$. Moreover $|Bu|\leq C|u|$ and
$$
(C{\bf 1})(x) \ = \ \int_{\partial\Omega}|k(x,y)| \d\sigma(y).
$$
Hence $C{\bf 1} \in L^{\infty}(\partial\Omega)$ and the assertion follows from Theorem \ref{Main_result}.
\end{proof}

\begin{rem}\label{rem:Glueck_Mui}
We observe that every boundary operator satisfying the assumptions
of \cite[Theorem 3.2]{Glueck_Mui_2026} also satisfies our assumptions in
Subsection \ref{subsec:setting}. Indeed, let
$B \in \mathcal{L}(\mathrm{L}^2(\partial\Omega))$ act boundedly on both
$\mathrm{L}^1(\partial\Omega)$ and $\mathrm{L}^\infty(\partial\Omega)$.
By \cite[Lemma 3.1(iii)]{Glueck_Mui_2026}, there exists a positive operator
$C \in \mathcal{L}(\mathrm{L}^2(\partial\Omega))$ which acts boundedly
on both $\mathrm{L}^1(\partial\Omega)$ and
$\mathrm{L}^\infty(\partial\Omega)$ and satisfies
$$
|Bu| \leq C|u|
$$
for every $u \in \mathrm{L}^2(\partial\Omega)$. In particular, 
$C \mathbf{1} \in \mathrm{L}^\infty(\partial\Omega)$.
\end{rem}

It is natural to ask whether the converse of Remark \ref{rem:Glueck_Mui}
also holds. Suppose that $B$ satisfies the assumptions of
Subsection \ref{subsec:setting}. Then $B$ acts boundedly on
$\mathrm{L}^\infty(\partial\Omega)$ since
$$
|Bu| \leq C|u| \leq \|u\|_{\mathrm{L}^\infty(\partial\Omega)} C\mathbf{1}
$$
for every $u \in \mathrm{L}^\infty(\partial\Omega)$. However,
boundedness of $B$ on $\mathrm{L}^1(\partial\Omega)$ is no longer
guaranteed, as the following example shows.

\begin{ex}\label{ex:Glueck_Mui}
Assume that $d \geq 2$. Choose $0 \leq b \in \mathrm{L}^{2}(\partial\Omega) \setminus \mathrm{L}^{\infty} (\partial\Omega)$
and define
$$
Bu = Cu = \int_{\partial\Omega} b(y)u(y) \d \sigma(y)
$$
for $u \in \mathrm{L}^{2}( \partial\Omega )$. So, $k(x,y) = b(y)$ in this case.
Then $C=B$ is a positive bounded operator on $\mathrm{L}^{2}(\partial\Omega)$. 
Since $\sigma(\partial\Omega) < \infty$, we have $b \in \mathrm{L}^{1}(\partial\Omega)$.
Therefore,
$$
C{\bf 1}  = \int_{\partial\Omega} b(y) \d \sigma(y) = \| b \|_{\mathrm{L}^{1}(\partial\Omega)}
$$
is constant on $\partial \Omega$ and thus contained in $\mathrm{L}^{\infty} ( \partial\Omega )$.
The assumptions of Theorem \ref{Main_result} are satisfied. However, $B$ does not act continuously 
on $\mathrm{L}^{1}(\partial\Omega)$. Otherwise the functional
$$
 \left\{  u \longmapsto \int_{\partial\Omega}b(y)u(y) \d\sigma(y) \right\}
$$
would be continuous on $\mathrm{L}^{1}( \partial\Omega )$. Then
$(\mathrm{L}^1(\partial\Omega))^{\ast} = \mathrm{L}^{\infty}( \partial\Omega )$ would imply
$b \in \mathrm{L}^{\infty}( \partial\Omega )$.
\end{ex}

\section{Proof of Theorem \ref{Main_result}}\label{proof_main_theorem}

We impose the assumptions of Subsection \ref{subsec:setting} for this section. Furthermore, let 
$\phi$ be an eigenfunction of $L(A,-C)$ corresponding to an eigenvalue $\mu \in \R$, 
that is 
$$
L(A,-C) \phi = \mu \phi,
$$ 
such that there exist constants $\delta, M > 0$ with
\begin{equation}\label{bounded_eigenfunction}
0<\delta\leq\phi\leq M<\infty
\end{equation}
almost everywhere in $\Omega$. Such an eigenfunction $\phi$ is constructed
independently in Section \ref{bounded_Eigenfunction} below.
We use (\ref{bounded_eigenfunction}) to derive an $\mathrm{L}^{\infty}$-bound of $\mathrm{e}^{-tL(A,B)}$ for $t > 0$.

\begin{prp}\label{L_infty_boundedness}
The semigroup $(\mathrm{e}^{-tL(A,B)})_{t \geq 0}$
acts boundedly on $\mathrm{L}^{\infty}(\Omega)$ with
$$
\left\| \mathrm{e}^{-tL(A,B)} \right\|_{\mathrm{L}^{\infty} \to \mathrm{L}^{\infty}} \ \leq \ \frac{M}{\delta} \mathrm{e}^{-t\mu} 
\qquad (t > 0).
$$
\end{prp}

\begin{proof}
For every $u \in \mathrm{L}^{\infty}(\Omega)$, we have
$$
\left| u \right| \ \leq \ \frac{1}{\delta} \left\| u \right\|_{\mathrm{L}^{\infty}(\Omega)} \phi.
$$
Using positivity and the eigenvalue equation, we obtain
$$
\mathrm{e}^{-tL(A,-C)} \left| u \right|
\leq  \frac{1}{\delta} \left\| u \right\|_{\mathrm{L}^{\infty}(\Omega)} \mathrm{e}^{-tL(A,-C)} \phi 
\leq  \frac{M}{\delta} \mathrm{e}^{-t\mu} \left\| u \right\|_{\mathrm{L}^{\infty}(\Omega)}.
$$
Then Lemma \ref{inequ_semigroup_B} implies that
\begin{equation}\label{L^infty_continuity}
\left| \mathrm{e}^{-tL(A, B)}u \right| \ \leq \ \mathrm{e}^{-tL(A,-C)} \left| u \right|
\end{equation}
for every $t > 0$ and every $u \in \mathrm{L}^{\infty}(\Omega) \subset \mathrm{L}^{2}(\Omega)$ which proves the claim. 
\end{proof}

\begin{lem}\label{L1_Linfty_semigroup}
For every $t>0$ the $\mathrm{L}^{2}$-adjoint $\mathrm{e}^{-tL(A, B)^{\ast}}$ extends uniquely
to a bounded operator on $\mathrm{L}^{1}(\Omega)$ and
$$
\left\| \mathrm{e}^{-tL(A, B)^{\ast}} \right\|_{\mathrm{L}^{1} \to \mathrm{L}^{1}} \ \leq \ 
\left\| \mathrm{e}^{-tL(A, B)} \right\|_{ \mathrm{L}^{\infty} \to \mathrm{L}^{\infty} } \ \leq\ \frac{M}{\delta} \mathrm{e}^{-t\mu}.
$$
\end{lem}

\begin{proof}
Let $u \in \mathrm{L}^{2}\left( \Omega \right)$. Since $\Omega$ has finite measure, 
$\mathrm{L}^{2}\left( \Omega \right)$ embeds continuously into $\mathrm{L}^{1}\left( \Omega \right)$. 
Hence, 
$$
\mathrm{e}^{-tL(A, B)^{\ast}}u \in \mathrm{L}^{2}\left( \Omega \right) \subset \mathrm{L}^{1}\left( \Omega \right). 
$$
Using Hahn-Banach, there exists $v \in \mathrm{L}^{\infty}( \Omega ) = \left( \mathrm{L}^{1}( \Omega ) \right)^{\ast}$ with 
$\| v \|_{\mathrm{L}^{\infty}(\Omega)} = 1$ such that
$$
\langle \mathrm{e}^{-tL(A, B)^{\ast}}u, v \rangle \ = \ \left\| \mathrm{e}^{-tL(A, B)^{\ast}}u \right\|_{\mathrm{L}^{1}(\Omega)}.
$$
Since $\Omega$ has finite measure, $\mathrm{L}^{\infty} \left( \Omega \right) \subset \mathrm{L}^{2} \left( \Omega \right)$.
Hence we obtain
\begin{align*}
\left\| \mathrm{e}^{-tL(A, B)^{\ast}}u \right\|_{\mathrm{L}^{1}(\Omega)} & = 
\left|  \langle \mathrm{e}^{-tL(A, B)^{\ast}}u, v \rangle \right| = \left|  \langle u, \mathrm{e}^{-tL(A, B)}v \rangle \right|
\leq \left\| \mathrm{e}^{-tL(A, B)}v \right\|_{\mathrm{L}^{\infty}(\Omega)} \ \| u \|_{\mathrm{L}^{1}(\Omega)} \\
\ \\
& \leq \left\| \mathrm{e}^{-tL(A, B)} \right\|_{ \mathrm{L}^{\infty} \to \mathrm{L}^{\infty} } \
\left\| v \right\|_{\mathrm{L}^{\infty}(\Omega)} \ \| u \|_{\mathrm{L}^{1}(\Omega)}
= \left\| \mathrm{e}^{-tL(A, B)} \right\|_{ \mathrm{L}^{\infty} \to \mathrm{L}^{\infty} } \ \| u \|_{\mathrm{L}^{1}(\Omega)}.
\end{align*}
Therefore, $\mathrm{e}^{-tL(A, B)^{\ast}}$ extends uniquely to a bounded operator on 
$\mathrm{L}^{1}(\Omega)$, with
$$
\left\| \mathrm{e}^{-tL(A, B)^{\ast}} \right\|_{\mathrm{L}^{1} \to \mathrm{L}^{1}} \ \leq \ 
\left\| \mathrm{e}^{-tL(A, B)} \right\|_{ \mathrm{L}^{\infty} \to \mathrm{L}^{\infty} }
$$
since $\mathrm{L}^{2}(\Omega)$ is dense in $\mathrm{L}^{1}(\Omega)$.
\end{proof}

For every $t>0$ the $\mathrm{L}^{2}$-adjoint $\mathrm{e}^{-tL(A, B)^{\ast}}$
is a bounded operator on $\mathrm{L}^{1}(\Omega)$ and on $\mathrm{L}^{2}(\Omega)$.
We now establish an $\mathrm{L}^{1}\left( \Omega \right)$-to-$\mathrm{L}^{2}\left( \Omega \right)$ estimate
by means of Nash's inequality 
\begin{equation} \label{Nash_inequality}
\exists C_{N} > 0 \ \forall v \in H^{1}( \Omega ) \ : \
\| v \|_{\mathrm{L}^{2}(\Omega)}^{2+\frac{4}{d}} \leq C_{N} \| v \|_{\mathrm{L}^{1}(\Omega)}^{\frac{4}{d}}
\| v \|_{H^{1}(\Omega)}^{2}.
\end{equation}

\begin{lem} \label{adjoint_semigroup_L1_L2}
Let $\lambda > 0$ be sufficiently large to satisfy \eqref{def_lambda_0} and
$$
\mu + \lambda + \alpha/2 \geq 0.
$$
Then, for every $t>0$, the extension of $\mathrm{e}^{-tL(A, B)^{\ast}}$ in Lemma \ref{L1_Linfty_semigroup}
maps $\mathrm{L}^1(\Omega)$ boundedly into $\mathrm{L}^2(\Omega)$. More precisely, there exists
a constant $K > 0$ such that
$$
\| \mathrm{e}^{-tL(A, B)^{\ast}} u \|_{\mathrm{L}^{2}\left( \Omega \right) } \ \leq \ 
K t^{-d/4} \ \exp\left(t (\lambda + \frac{\alpha}{2}) \right) \ \left\| u \right\|_{\mathrm{L}^{1} \left( \Omega \right)}
$$
for every $u \in \mathrm{L}^{1} \left( \Omega \right)$ and $t>0$.\\
\end{lem}

\begin{proof} \
\begin{enumerate}[i)]
\item By the definition of the adjoint form we obtain
$$
\Re \tilde{a}(A,B)^{*}(u,u) = \Re \tilde{a}(A,B)(u,u).
$$
Thus, by Remark \ref{a(B)_Nash},
\begin{equation} \label{Ellipticity_A}
\Re \tilde{a}(A, B)^{\ast}(u,u) \ = \ \Re \tilde{a}(A, B)(u,u) \ \geq \ \frac{\alpha}{2} \| \nabla u \|_{\mathrm{L}^{2}(\Omega)^{d}}^{2}
\end{equation}
for every $u \in D \left( \tilde{a}(A, B)^{\ast} \right)$.

\item The semigroup associated with $\tilde{a}(A, B)^{\ast}$
is $(\mathrm{e}^{-t\tilde{L}(A, B)^{\ast}})_{t \geq 0}$. Let $u \in D ( \tilde{L}(A, B)^{\ast} )$ and define
$$
v(t) = \mathrm{e}^{-\frac{\alpha t}{2}} \mathrm{e}^{-t\tilde{L}(A, B)^{\ast}} u \in 
D ( \tilde{L}(A, B)^{\ast} ) \subset \mathrm{L}^{2} \left( \Omega \right)
$$
for $t \geq 0$. Since $\Omega$ has finite measure, both $v(t)$ and $u$ belong to $\mathrm{L}^{1} \left( \Omega \right)$.
By Proposition \ref{Semigroup_adjustment}, we have
$$
\mathrm{e}^{-t\tilde{L}(A, B)^{\ast}} = \mathrm{e}^{-t\lambda}\mathrm{e}^{-tL(A, B)^{\ast}}
$$
and by Lemma \ref{L1_Linfty_semigroup},
$$
\left\| v(t) \right\|_{\mathrm{L}^{1} \left( \Omega \right)} \ \leq \ \mathrm{e}^{- t (\lambda + \frac{\alpha}{2})} \ 
\left\| \mathrm{e}^{-tL(A, B)^{\ast}} \right\|_{\mathrm{L}^{1} \to \mathrm{L}^{1}} \ 
\left\| u \right\|_{\mathrm{L}^{1} \left( \Omega \right)}
\leq \ \frac{M}{\delta} \exp \left(-t(\mu + \lambda + \frac{\alpha}{2}) \right) 
\left\| u \right\|_{\mathrm{L}^{1} \left( \Omega \right)}.
$$
Since $u \in D( \tilde{L}(A, B)^{\ast} )$, standard semigroup theory implies that the map $s \mapsto v(s)$ is 
continuously differentiable in $\mathrm{L}^{2} \left( \Omega \right)$. Therefore,
\begin{align*}
\frac{\d}{\d s} \| v(s) \|^{2}_{\mathrm{L}^{2}\left( \Omega \right)} & = 
2 \Re \langle v^{\prime}(s), v(s) \rangle_{\mathrm{L}^{2}\left( \Omega \right)}
 = - 2 \Re \langle \tilde{L}(A, B)^{\ast} v(s), v(s)  \rangle_{\mathrm{L}^{2}\left( \Omega \right)} 
- \alpha \left\| v(s) \right\|_{\mathrm{L}^{2}\left( \Omega \right)}^{2} & \\
& = - \left( 2 \Re  \tilde{a}(A, B)^{\ast}(v(s), v(s)) + \alpha \left\| v(s) \right\|_{\mathrm{L}^{2}\left( \Omega \right)}^{2} \right) 
\leq - \alpha  \| v(s) \|_{H^{1}(\Omega)}^{2} &
\end{align*}
by (\ref{Ellipticity_A}). If $v(t) = 0$, the claimed estimate is trivial. Hence we may assume
that $v(t) \neq 0$. By the semigroup property, we have
$$
v(t) = \mathrm{e}^{-\frac{\alpha}{2}(t-s)} \mathrm{e}^{-(t-s)\tilde{L}(A,B)^*} v(s)
$$
for every $s \in [0,t]$. Consequently, $v(s) \neq 0$ for every $s \in [0,t]$, since otherwise $v(t) = 0$.
We apply Nash's inequality \eqref{Nash_inequality} to obtain
$$
\frac{\d}{\d s} \| v(s) \|^{2}_{\mathrm{L}^{2}\left( \Omega \right)} \ \leq \
 - \alpha  \| v(s) \|_{H^{1}(\Omega)}^{2} \ \leq \ - \frac{\alpha}{C_{N}}  
\frac{ \| v(s) \|_{\mathrm{L}^{2}(\Omega)}^{2+\frac{4}{d}} }{ \| v(s) \|_{\mathrm{L}^{1}(\Omega)}^{\frac{4}{d}}  }.
$$
The chain rule therefore gives 
\begin{align*}
\frac{\d}{\d s} \left( \| v(s) \|^{2}_{\mathrm{L}^{2}\left( \Omega \right)} \right)^{-\frac{2}{d}} 
\ & \geq \ \left( -\frac{2}{d}  \right) \left( \| v(s) \|^{2}_{\mathrm{L}^{2}\left( \Omega \right)} \right)^{-\frac{2}{d}-1}
 \left( - \frac{\alpha}{C_{N}} \right)  
\frac{ \| v(s) \|_{\mathrm{L}^{2}(\Omega)}^{2+\frac{4}{d}} }{ \| v(s) \|_{\mathrm{L}^{1}(\Omega)}^{\frac{4}{d}}  } 
 = \ \frac{2 \alpha}{d C_{N}} \ \| v(s) \|_{\mathrm{L}^{1}(\Omega)}^{-\frac{4}{d}} & \\
\ \\
& \geq \ \frac{2 \alpha }{d C_{N}} \ \left( \frac{\delta}{M} \right)^{4/d} \exp \left( \frac{4s}{d}(\mu + \lambda  + \frac{\alpha}{2} ) \right) 
\left\| u \right\|_{\mathrm{L}^{1} \left( \Omega \right)}^{-\frac{4}{d}} & \\
\ \\
& \geq \ \frac{2 \alpha }{d C_{N}} \ \left( \frac{\delta}{M} \right)^{4/d} 
\left\| u \right\|_{\mathrm{L}^{1} \left( \Omega \right)}^{-\frac{4}{d}} &
\end{align*}
since $\mu + \lambda  + \frac{\alpha}{2} \geq 0$ by the choice of $\lambda$. Integrating over $[0,t]$, we obtain
$$
\| v(t) \|_{\mathrm{L}^{2}\left( \Omega \right)}^{-\frac{4}{d}} 
 = \ \int_{0}^{t}  \frac{\d}{\d s} \ \| v(s) \|_{\mathrm{L}^{2}\left( \Omega \right)}^{-\frac{4}{d}} \d s 
+ \| u \|_{\mathrm{L}^{2}\left( \Omega \right)}^{-\frac{4}{d}} \geq 
\frac{2 \alpha }{d C_{N}} \left( \frac{\delta}{M} \right)^{4/d} 
\left\| u \right\|_{\mathrm{L}^{1} \left( \Omega \right)}^{-\frac{4}{d}} t 
$$
Consequently,
$$
\| \mathrm{e}^{-\frac{\alpha t}{2}} \mathrm{e}^{-t\tilde{L}(A, B)^{\ast}} u \|_{\mathrm{L}^{2}\left( \Omega \right) } \ = \ 
\| v(t) \|_{\mathrm{L}^{2}\left( \Omega \right) } \ \leq \
\frac{M}{\delta} \left( \frac{d C_{N}}{2 \alpha} \right)^{d/4} \ t^{-d/4} \ 
\left\| u \right\|_{\mathrm{L}^{1} \left( \Omega \right)}
$$
For every $u \in D ( \tilde{L}(A, B)^{\ast} )$ we conclude
$$
\| \mathrm{e}^{-t\tilde{L}(A, B)^{\ast}} u \|_{\mathrm{L}^{2}\left( \Omega \right) } \ \leq \
\frac{M}{\delta} \left( \frac{d C_{N}}{2 \alpha} \right)^{d/4} \ t^{-d/4} \ \mathrm{e}^{\frac{\alpha t}{2}} \
\left\| u \right\|_{\mathrm{L}^{1} \left( \Omega \right)}.
$$

\item Since $-\tilde{L}(A,B)^{\ast}$ generates a $C_{0}$-semigroup,
the domain $D(\tilde{L}(A,B)^{\ast})$ is dense in $\mathrm{L}^{2}(\Omega)$.
Since $\mathrm{L}^{2}(\Omega)$ is continuously and densely embedded in $\mathrm{L}^{1}(\Omega)$, we conclude that
$\mathrm{e}^{-tL(A,B)^{\ast}}$ satisfies
$$
\exists K > 0 \ \forall t > 0 \ \forall u \in \mathrm{L}^{1} \left( \Omega \right) \ : \
\| \mathrm{e}^{-tL(A, B)^{\ast}} u \|_{\mathrm{L}^{2}\left( \Omega \right) } \ \leq \ 
K t^{-d/4} \ \exp\left(t (\lambda + \frac{\alpha}{2}) \right) \ \left\| u \right\|_{\mathrm{L}^{1} \left( \Omega \right)}
$$
where we used $\mathrm{e}^{-t\tilde{L}(A, B)^{\ast}} = \mathrm{e}^{-t\lambda} \mathrm{e}^{-tL(A, B)^{\ast}}$.
\end{enumerate}
\end{proof}

Finally we are able to prove Theorem \ref{Main_result}.

\begin{proof}[Proof of Theorem \ref{Main_result}]
Let $t > 0$ be arbitrary but fixed and consider the bounded operator
$\mathrm{e}^{-tL(A, B)^{\ast}} \colon \mathrm{L}^{1}( \Omega ) \to \mathrm{L}^{2} ( \Omega )$ obtained in 
Lemma \ref{adjoint_semigroup_L1_L2}. By duality there exists a unique bounded linear operator
$T(t) \colon \mathrm{L}^{2}\left( \Omega \right) \to \mathrm{L}^{\infty}\left( \Omega \right)$ such that
$$
\langle u, \mathrm{e}^{-tL(A, B)^{\ast}}v  \rangle_{\mathrm{L}^{2}(\Omega)} = \langle T(t)u, v \rangle_{\mathrm{L}^{2}(\Omega)}
$$
for every $u \in \mathrm{L}^{2}\left( \Omega \right)$ and every $v \in \mathrm{L}^{1}\left( \Omega \right)$. Moreover,
$$
\|  T(t) \|_{\mathrm{L}^{2} \to \mathrm{L}^{\infty}} = \|  \mathrm{e}^{-tL(A, B)^{\ast}} \|_{\mathrm{L}^{1} \to \mathrm{L}^{2}} 
\leq K t^{-d/4} \ \exp\left(t (\lambda + \frac{\alpha}{2}) \right).
$$
Now, let $u$ and $v$ both be in $\mathrm{L}^{2}\left( \Omega \right)$ and remember 
$\mathrm{L}^{2}\left( \Omega \right) \subset \mathrm{L}^{1}\left( \Omega \right)$. Then,
$$
\langle \mathrm{e}^{-tL(A, B)} u, v \rangle_{\mathrm{L}^{2}(\Omega)} 
= \langle u, \mathrm{e}^{-tL(A, B)^{\ast}}v \rangle_{\mathrm{L}^{2}(\Omega)} = \langle T(t)u, v \rangle_{\mathrm{L}^{2}(\Omega)}  
$$
since $\left( \mathrm{e}^{-tL(A,B)}\right)^{\ast} = \mathrm{e}^{-tL(A,B)^{\ast}}$. Hence
$\mathrm{e}^{-tL(A, B)} u = T(t)u$
for every $u \in \mathrm{L}^{2} \left( \Omega \right)$.
\end{proof}

\section{Construction of a strictly positive and bounded eigenfunction}\label{bounded_Eigenfunction}

The results of this section are independent of the boundary operator
$B$ considered in the preceding sections and may be of interest in
their own right. We focus exclusively on the elliptic operator
$L(A,-C)$ under the following assumptions.\\
\ \\
Let $\Omega \subset \R^{d}$, $d \in \N$, be a bounded
Lipschitz domain and let $A \colon \Omega \to \R^{d \times d}$
be uniformly elliptic with bounded measurable coefficients.
Furthermore, let $C \in \mathcal{L}(\mathrm{L}^2(\partial\Omega))$
be a positive operator satisfying
$$
C\mathbf{1} \in \mathrm{L}^{\infty}(\partial\Omega).
$$
The sesquilinear form $a(A,-C)$ and its associated operator $L(A,-C)$
are defined as in Section \ref{form_a}. Our aim is to construct an eigenfunction 
$\phi$ of $L(A,-C)$ corresponding to an eigenvalue $\mu \in \R$ such that
$$
0 < \delta \leq \phi \leq M < \infty
$$
almost everywhere in $\Omega$ for some constants $\delta,M > 0$.
We proceed in three steps:
\begin{enumerate}
    \item Existence of a positive eigenfunction $\phi$ by the
    Krein-Rutman theorem,
    \item Upper bound for $\phi$ via Moser iteration,
    \item Lower bound for $\phi$ by comparison with the
    Neumann semigroup.
\end{enumerate}

\begin{rem}
The assumption $C\mathbf{1} \in \mathrm{L}^{\infty}(\partial\Omega)$
is required only to establish the upper bound for $\phi$.
Neither the existence of a positive eigenfunction nor the derivation
of a strictly positive lower bound relies on this assumption.
\end{rem}

\subsection{Krein-Rutman argumentation}\label{existence_phi}

For a sufficiently large $0 < \lambda$ we define
$$
R_{\lambda} = \left( \lambda + L(A,-C) \right)^{-1} \in \mathcal{L} \left( \mathrm{L}^{2}(\Omega) \right).
$$
To satisfy the conditions of the Krein-Rutman theorem in $\mathrm{L}^{2}(\Omega, \R)$, we must show 
that $R_{\lambda}$ is a compact and positive operator in $\mathrm{L}^{2}(\Omega, \R)$ and that the 
spectral radius $\rho(R_{\lambda})$ of $R_{\lambda}$ is strictly positive. The positivity is implied by 
$$
R_{\lambda}v = \int_{0}^{\infty} \mathrm{e}^{- \lambda t}  \mathrm{e}^{-tL(A,-C)}v \d t \geq 0 
$$
for $0 \leq v \in \mathrm{L}^{2}(\Omega, \R)$. Moreover, by \cite[Proposition 2.2(ii)]{Glueck_Mui_2026}, $L(A,-C)$ 
has compact resolvents. 
Since $R_\lambda$ is positive, its restriction to $\mathrm{L}^2(\Omega,\mathbb{R})$ is compact
as well. It remains to show that the spectral radius 
$$
\rho(R_{\lambda}) = \sup \left\{ |\mu| \ : \ \mu \in \sigma(R_{\lambda}) \right\}
$$
is strictly positive. Please note that 
$$
\rho(R_{\lambda}) = \lim_{n \to \infty} \| R_{\lambda}^{n} \|_{\mathrm{L}^{2} \to \mathrm{L}^{2}}^{1/n}.
$$

\begin{lem}\label{1_Neumann_eigenvalue}
Let $\lambda > 0$ be sufficiently large with
$\lambda \in \rho\left( -L(A,0) \right) \cap \rho\left( -L(A,-C) \right)$.
\begin{enumerate}[i)] 
\item Then ${\bf 1}$ is an eigenfunction to the eigenvalue $\lambda^{-1} > 0$ of the Neumann resolvent 
$$
R_{\lambda, 0} = \left( \lambda + L(A,0) \right)^{-1} \in \mathcal{L} \left( \mathrm{L}^{2}(\Omega) \right).
$$
Hence $\rho(R_{\lambda, 0}) \geq \lambda^{-1}$ is implied.
\item Furthermore $0 < \lambda^{-1} \leq \rho(R_{\lambda, 0}) \leq \rho(R_{\lambda})$ is true.\\
\end{enumerate}
\end{lem}

\begin{proof}
\begin{enumerate}[i)]
\item For every $v \in H^{1}(\Omega)$ we infer
$$
a(A, 0)({\bf 1}, v) = \int_{\Omega} A \nabla {\bf 1} \cdot \overline{\nabla v} \d x = 0 =\langle {\bf 0}, v \rangle_{\mathrm{L}^{2}(\Omega)}.
$$
Hence ${\bf 1} \in D\left( L(A, 0) \right)$ and $L(A, 0) {\bf 1} = 0$ is true almost everywhere in $\Omega$. We conclude
$$
\left( \lambda + L(A,0) \right) {\bf 1} = \lambda {\bf 1}
$$ 
which implies $R_{\lambda, 0}  {\bf 1} = \lambda^{-1}  {\bf 1}$.\\
\item We show $0 \leq R_{\lambda, 0} \leq R_{\lambda}$ first. Set $B = 0$ and use Lemma \ref{inequ_semigroup_B}
to obtain 
$$
0 \leq \mathrm{e}^{-tL(A,0)} u \leq e^{-tL(A,-C)}u
$$
for $0 \leq u \in \mathrm{L}^{2}(\Omega)$. Consequently,
$$
R_{\lambda, 0} u = \int_{0}^{\infty} \mathrm{e}^{-\lambda t}  \mathrm{e}^{-tL(A,0)}u \d t \leq 
\int_{0}^{\infty} \mathrm{e}^{-\lambda t}  \mathrm{e}^{-tL(A,-C)}u \d t = R_{\lambda} u
$$
for $0 \leq u \in \mathrm{L}^{2}(\Omega)$ implies $0 \leq R_{\lambda, 0} \leq R_{\lambda}$. For any 
$n \in \N$ we further infer that
$$
0 \leq R_{\lambda, 0}^{n} \leq R_{\lambda}^{n}
$$ 
is true and therefore
$$
0 < \lambda^{-1} \leq \rho(R_{\lambda, 0}) = \lim_{n \to \infty} \| R_{\lambda, 0}^{n} \|^{1/n} \leq 
\lim_{n \to \infty} \| R_{\lambda}^{n} \|^{1/n} = \rho(R_{\lambda}) 
$$
proves the claim.
\end{enumerate}
\end{proof}

\begin{thm}\label{mu_eigenvalue}
There exists an eigenfunction $0 \leq \phi \in D\left( L(A, -C) \right)$ of  $L(A, -C)$ to an eigenvalue $\mu \in (-\infty,0]$, i.e.
$L(A, -C) \phi = \mu \phi$.
\end{thm}

\begin{proof}
The resolvent $R_{\lambda}$ is a positive and compact operator with $0 < \rho(R_{\lambda})$. Hence by Krein-Rutman Theorem
the spectral radius $\rho(R_{\lambda})$ is an eigenvalue of $R_{\lambda}$ with an eigenfunction 
$0 \leq \phi \in \mathrm{L}^{2}(\Omega, \R)$. Hence
$\phi = \rho(R_{\lambda})^{-1} R_{\lambda}\phi$ belongs to $D\left( L(A, -C) \right)$ and satisfies
$$
L(A, -C) \phi = \mu \phi
$$
for $\mu = \rho(R_{\lambda})^{-1} - \lambda \leq 0$ by Lemma \ref{1_Neumann_eigenvalue}.
\end{proof}

\subsection{Upper bound of $\phi$ via Moser iteration}

We prove that the positive eigenfunction $\phi$ of Subsection \ref{existence_phi} is contained in $L^{\infty}(\Omega)$. 
For the case of $d=1$, the boundedness of $\phi$ follows immediately from $\phi \in H^{1}(\Omega)$ 
and the Sobolev embedding $H^1(\Omega) \hookrightarrow \mathrm{L}^{\infty}(\Omega)$.
In the following we always consider $d \geq 2$ and set
$$
\kappa =
\begin{cases}
2, & d=2,\\
\dfrac{d-1}{d-2}, & d>2.
\end{cases}
$$
We have $\kappa > 1$. The main steps of our argumentation are:

\begin{enumerate}
\item For $p \geq 2$ the Sobolev embedding theorem yields  a constant $S>0$ satisfying
$$
\| \phi^{p/2} \|_{\mathrm{L}^{2\kappa}(\Omega)}^{2} \leq 
S \left( \left\| \nabla ( \phi^{p/2} ) \right\|_{\mathrm{L}^{2}(\Omega)^{d}}^{2} + 
\left\| \phi^{p/2} \right\|_{\mathrm{L}^{2}(\Omega)}^{2} \right).
$$
Using $\| \phi^{p/2} \|_{\mathrm{L}^{2\kappa}(\Omega)}^{2} = \| \phi \|_{\mathrm{L}^{p \kappa}(\Omega)}^{p}$ and
$\left\| \phi^{p/2} \right\|_{\mathrm{L}^{2}(\Omega)}^{2} = \left\| \phi \right\|_{\mathrm{L}^{p}(\Omega)}^{p}$ we obtain 
\begin{equation}
\| \phi \|_{\mathrm{L}^{p \kappa}(\Omega)}^{p} \leq 
S \left( \left\| \nabla ( \phi^{p/2} ) \right\|_{\mathrm{L}^{2}(\Omega)^{d}}^{2} + \left\| \phi \right\|_{\mathrm{L}^{p}(\Omega)}^{p} \right).
\end{equation}

\item Lemma \ref{truncation_lemma} gives 
$$
\left\| \nabla ( \phi^{p/2} ) \right\|_{\mathrm{L}^{2}(\Omega)^{d}}^{2} \ \leq \ Kp^{2} 
\left\| \phi \right\|_{\mathrm{L}^{p}(\Omega)}^{p}
$$
for a constant $K \geq 1$ and $p \geq 2$ which implies
$$
\| \phi \|_{\mathrm{L}^{p \kappa}(\Omega)}^{p} \leq \tilde{K}p^{2} \left\| \phi \right\|_{\mathrm{L}^{p}(\Omega)}^{p}.
$$

\item In Theorem \ref{iteration_thm} we apply this estimate repeatedly to prove $\phi \in \mathrm{L}^{\infty}(\Omega)$
by a Moser iteration. We start by choosing $p_{0} = 2$, define $p_{n+1}=\kappa p_{n}$ and obtain
$$
\| \phi \|_{\mathrm{L}^{p_{n}}(\Omega)} \ \leq \ \left( \tilde{K} p_{n-1}^{2} \right)^{1/p_{n-1}} 
\| \phi \|_{\mathrm{L}^{p_{n-1}}(\Omega)} \ \leq \ \| \phi \|_{\mathrm{L}^{2}(\Omega)} 
\prod_{j=0}^{n-1} \left( \tilde{K} p_{j}^{2} \right)^{1/p_{j}}.
$$
Using the convergence of an infinite product on the right hand side gives
$$
\| \phi \|_{\mathrm{L}^{p_{n}}(\Omega)} \ \leq \ M \| \phi \|_{\mathrm{L}^{2}(\Omega)} 
$$
for a constant $M > 0$ and any $n \in \N$.

\item Let $a > M  \| \phi \|_{\mathrm{L}^{2}(\Omega)}$ be arbitrary and define $A = \left\{  x \in \Omega \ : \ \phi(x) > a \right\}$.
Then
$$
\left| A \right| = \int_{A} {\bf 1} \d x \leq a^{-p_{n}} \int_{A} \phi^{p_{n}} \d x 
\leq  a^{-p_{n}}  \| \phi \|_{\mathrm{L}^{p_{n}}(\Omega)}^{p_{n}}
\leq \left( \frac{M \| \phi \|_{\mathrm{L}^{2}(\Omega)}}{a} \right)^{p_{n}} \to 0
$$
for $n \to \infty$ implies $\left| A \right| = 0$. Hence $\phi \in L^\infty(\Omega)$ with
$$
0 \ \leq \ \phi \leq M  \| \phi \|_{\mathrm{L}^{2}(\Omega)}
$$
almost everywhere in $\Omega$.
\end{enumerate}

We first prove the $H^1$-estimate for powers of $\phi$ which is needed
in the iteration. The formal choice of $\phi^{p-1}$ as a test function
in the weak eigenvalue equation is not justified at this point.
Therefore, we approximate this function by power truncations.
We start our argumentation with a rather technical but useful proposition.

\begin{prp}\label{truncations_phi}
Let $n\in\mathbb N$, $p \geq 2$.  For $t > 0$, define
$$
F_{n}(t)=t(t\wedge n)^{p-2}, \quad G_{n}(t)=t(t\wedge n)^{(p-2)/2} 
$$
and set $F_{n}(0) = 0 = G_{n}(0)$. Then $F_{n} \circ \phi$ and $G_{n} \circ \phi$ are both contained in 
$H^{1}(\Omega)$ with
$$
\begin{aligned}
\text{a)}\quad & \nabla \left( F_{n}( \phi ) \right) = F_{n}^{\prime}(\phi) \nabla \phi  \quad \text{and} \\[0.5em]
\text{b)}\quad & \nabla \left( G_{n}( \phi ) \right) = G_{n}^{\prime}(\phi) \nabla \phi
\end{aligned}
$$
almost everywhere in $\Omega$.
\end{prp}

\begin{proof}
We will only prove the claim for $F_{n}( \phi )$ since the same arguments apply to  $G_{n}( \phi )$. 
Our argumentation is based on \cite[Theorem 2.1.11]{Ziemer89} which states that
$$
\psi \circ u \in H^{1}(\Omega) \ \text{with} \ \partial_{j} (\psi \circ u) = \psi^{\prime}(u) \partial_{j} u
$$
holds almost everywhere in $\Omega$ for $\psi \colon \R \to \R$ being Lipschitz continuous and
$u \in H^{1}(\Omega)$ being real-valued.
\begin{enumerate}[i)]
\item We show that $F_{n}$ is Lipschitz continuous in $[0,\infty)$. For $t > n$ the derivative of $F_{n}$
at $t$ is given by $F_{n}^{\prime}(t) = n^{p - 2}$. For $0<t<n$ it is given by 
$$
F_{n}^{\prime}(t) = (p-1) t^{p - 2} \leq (p-1) n^{p - 2}. 
$$
Using the mean value theorem for $0 \leq s \leq t \leq n$ we infer that
$$
\left| F_{n}(t) - F_{n}(s) \right| \ \leq \ (p-1) n^{p - 2} |t-s|
$$
is true. Similarly we show Lipschitz continuity on $[n, \infty)$. Now let 
$$
0 \leq s \leq n \leq t < \infty
$$ 
with $s \neq t$ then
\begin{align*}
\left| F_{n}(t) - F_{n}(s) \right| & \leq  \left| F_{n}(t) - F_{n}(n) \right| + \left| F_{n}(n) - F_{n}(s) \right| \\
& \leq (p-1) n^{p - 2} (t-n) + (p-1) n^{p - 2} (n-s) = (p-1) n^{p - 2} (t-s)  
\end{align*}
is true and therefore $F_{n}$ is Lipschitz continuous on $[0,\infty)$.
\item Since $F_{n}(0) = 0$, we can extend $F_{n}$ continuously to the entire set $\R$ with $0$ on $(-\infty,0)$ 
without losing Lipschitz continuity.
\item The claim is a direct implication of the cited result above since $\phi \in H^{1}(\Omega)$ is positive.
\end{enumerate}
\end{proof}

Let us now focus on the central argument of this subsection. Notice that the formal choice of $v=\phi^{p-1}$
in the weak eigenvalue equation is not justified before one knows that the relevant power of $\phi$ is contained
in $H^{1}(\Omega)$. The following truncation argument supplies this missing step.

\begin{lem}\label{truncation_lemma}
For $p \geq 2$ assume that  
$\phi \in \mathrm{L}^{p}(\Omega)$ and $\gamma(\phi) \in \mathrm{L}^{p}(\partial \Omega)$
are satisfied. Then $\phi^{p/2} \in H^{1}(\Omega)$. Moreover, there exists a constant $K \geq 1$, independent
of $p$, such that
\begin{equation}\label{power_truncation}
\left\| \nabla ( \phi^{p/2} ) \right\|_{\mathrm{L}^{2}(\Omega)^{d}}^{2} \ \leq \ Kp^{2} 
\left\| \phi \right\|_{\mathrm{L}^{p}(\Omega)}^{p}.
\end{equation}
\end{lem}

\begin{proof}
For $n \in \N$, let $F_{n}$ and $G_{n}$ be the power truncations of Proposition \ref{truncations_phi}.
We define 
$$
\begin{aligned}
\text{1)}\quad & v_{n} = F_{n} \circ \phi = \phi \phi_{n}^{p-2} \in H^{1}(\Omega)  \quad \text{and} \\[0.5em]
\text{2)}\quad & w_{n} = G_{n} \circ \phi = \phi \phi_{n}^{(p-2)/2} \in H^{1}(\Omega)
\end{aligned}
$$
with $\phi_{n} = \min\{ \phi, n\}$. The following proof is divided into several smaller steps.

\begin{enumerate}[i)]
\item Notice that $w_{n}$ converges pointwise to $\phi^{p/2}$ almost everywhere and 
$$
0 \ \leq \ w_{n}^{2} \ \leq \ \phi^{p}
$$
holds almost everywhere in $\Omega$ with $\phi^{p} \in \mathrm{L}^{1}(\Omega)$. Hence the dominated convergence 
theorem gives a strong convergence of 
$(w_{n})_{n \in \N}$ to $\phi^{p/2}$ in $\mathrm{L}^{2}(\Omega)$.\\

\item In the following argumentation we prove that $(w_{n})_{n \in \N}$ is a bounded sequence in $H^{1}(\Omega)$. 
In that case, there exists a subsequence of $(w_{n})_{n \in \N}$, which we do not relabel, and a function $w \in H^{1}(\Omega)$ 
such that
$$
w_{n} \ \rightharpoonup \ w  
$$
in $H^{1}(\Omega)$. Since $w_{n} \to \phi^{p/2}$ strongly in $\mathrm{L}^{2}(\Omega)$, it follows
$$
\phi^{p/2} = w \in H^{1}(\Omega).
$$
In fact, the embedding $I \colon H^{1}(\Omega) \to \mathrm{L}^{2}(\Omega)$ with $Iu = u$ is continuous and so
$$
\langle I(w_{n} - w), v \rangle_{\mathrm{L}^{2}(\Omega)} = \langle w_{n} - w, I^{\ast} v \rangle_{H^{1}(\Omega)}
$$
holds for every $v \in \mathrm{L}^{2}(\Omega)$ where $I^{\ast}$ denotes the adjoint of $I$. Consequently,
$$
w_{n} = I w_{n} \ \rightharpoonup \ I w = w
$$
in $\mathrm{L}^{2}(\Omega)$ which implies $w = \phi^{p/2}$ since weak limits are unique.

\item Set 
$$
c_{p} = \frac{4(p-1)}{p^{2}} \in (0,1].
$$
For every $t > 0$ with $t \neq n$ we conclude that
$$
F_{n}^{\prime}(t) \ \geq \ c_{p} \left( G_{n}^{\prime}(t) \right)^{2}
$$
is true. Notice that $v_{n}$ are contained in $H^{1}(\Omega)$ and Proposition \ref{truncations_phi}
implies
$$
\Re \int_{\Omega} A \nabla \phi \cdot \nabla v_{n} \d x \geq \alpha  \int_{\Omega} F_{n}^{\prime}(\phi) | \nabla \phi |^{2} \d x 
\geq \alpha c_{p} \int_{\Omega} \underbrace{\left| G_{n}^{\prime}(\phi) \nabla \phi \right|^{2}}_{=  | \nabla w_{n} |^{2}} \d x 
$$
The weak eigenvalue equation is given by
\begin{equation}
\int_{\Omega} A \nabla \phi \cdot \overline{\nabla v} \d x - \langle C \gamma(\phi), \gamma(v) \rangle_{\mathrm{L}^{2}(\partial \Omega)}
= \langle L(A,-C)\phi, v \rangle_{\mathrm{L}^{2}(\Omega)} = \mu \int_{\Omega} \phi \overline{v} \d x
\end{equation}
for every $v \in H^{1}(\Omega)$. Using $v_{n}$ as a test function results in
\begin{equation}\label{weak_eigenvalue_result_v_n}
\alpha c_{p}  \| \nabla w_{n} \|_{\mathrm{L}^{2}(\Omega)^{d}}^{2} \leq |\mu| \int_{\Omega} \phi^{2} \phi_{n}^{p-2} \d x
+ \left| \langle C \gamma(\phi), \gamma(v_{n}) \rangle_{\mathrm{L}^{2}(\partial \Omega)} \right|.
\end{equation}

\item Focus on $\left| \langle C \gamma(\phi), \gamma(v_{n}) \rangle_{\mathrm{L}^{2}(\partial \Omega)} \right|$ next. 
We use \cite[Theorem A.2]{MaggiVillani2005} to argue that
$$
\gamma(v_{n}) = \gamma (F_{n}(\phi)) = F_{n}(\gamma(\phi)) = \gamma(\phi) (\gamma(\phi) \wedge n)^{p-2}
$$
is true. Notice that 
$$
0 \leq \gamma(\phi) ( \gamma(\phi) \wedge n)^{p-2} \leq \gamma(\phi)^{p-1}
$$ 
holds pointwise and for $p' = p/(p-1)$ we conclude to
$$
\| \gamma(\phi)(\gamma(\phi) \wedge n)^{p-2} \|_{\mathrm{L}^{p'}(\partial \Omega)} \leq 
\| \gamma(\phi)^{p-1} \|_{\mathrm{L}^{p'}(\partial \Omega)} 
= \| \gamma(\phi) \|_{\mathrm{L}^{p}(\partial \Omega)}^{p-1}.
$$
Furthermore, $C$ is $\mathrm{L}^{\infty}$-continuous since 
$$
|Cu| \leq C|u| \leq \| u \|_{\mathrm{L}^{\infty}(\partial \Omega)} \ C{\bf 1}
$$
holds for $u \in \mathrm{L}^{\infty}(\partial \Omega)$ due to the positivity of $C$. The Riesz-Thorin interpolation theorem 
implies a $\mathrm{L}^{p}$-boundedness for every $2 \leq p \leq \infty$. Hence, 
there exists a constant $M_{C} > 0$ such that
$$
\left\| C \right\|_{\mathrm{L}^{p} \to \mathrm{L}^{p}} \ \leq \ M_{C}
$$
is true for every $p \in [2,\infty]$. Hence we use Hölder's inequality to conclude to
$$
\left| \langle C \gamma(\phi), \gamma(v_{n}) \rangle_{\mathrm{L}^{2}(\partial \Omega)} \right| \ \leq \ M_{C} 
\| \gamma(\phi) \|_{\mathrm{L}^{p}(\partial \Omega)}^{p}.
$$

\item Also $ \phi^{2} \phi_{n}^{p-2} \leq \phi^{p}$ pointwise almost everywhere in $\Omega$ and therefore
(\ref{weak_eigenvalue_result_v_n}) implies
\begin{equation}\label{weak_eigenvalue_result_w_n}
\alpha c_{p}  \| \nabla w_{n} \|_{\mathrm{L}^{2}(\Omega)^{d}}^{2} \leq |\mu| \| \phi \|_{\mathrm{L}^{p}( \Omega)}^{p}
+ M_{C} \| \gamma(\phi) \|_{\mathrm{L}^{p}(\partial \Omega)}^{p}.
\end{equation}
Furthermore, 
$$
\| w_{n} \|_{\mathrm{L}^{2}( \Omega)}^{2} = \int_{\Omega} \phi^{2} \phi_{n}^{p-2} \d x \leq 
\| \phi \|_{\mathrm{L}^{p}( \Omega)}^{p}
$$
is true. Hence $(w_{n})_{n \in \N}$ is a bounded sequence in $H^{1}(\Omega)$. By i) and ii) we conclude that 
$\phi^{p/2}$ is contained in $H^{1}(\Omega)$. Furthermore, $w_{n}$ converges weakly to $\phi^{p/2}$ in $H^{1}(\Omega)$
but strongly in $\mathrm{L}^{2}( \Omega)$. This implies a weak convergence of $\nabla w_{n}$ to $\nabla \phi^{p/2}$
in $\mathrm{L}^2(\Omega)^{d}$. Proposition 3.5 (iii) in \cite{Brezis11} states:
$$
\| \nabla \phi^{p/2} \|_{\mathrm{L}^2(\Omega)^{d}}^{2} \ \leq \ \liminf_{n \to \infty}  \| \nabla w_{n} \|_{\mathrm{L}^2(\Omega)^{d}}^{2}.
$$
Passing to the limit in $(\ref{weak_eigenvalue_result_w_n})$, we obtain 
$$
\alpha c_{p} \| \nabla \phi^{p/2} \|_{\mathrm{L}^2(\Omega)^{d}}^{2} \ \leq \ |\mu| \| \phi^{p/2} \|_{\mathrm{L}^{2}( \Omega)}^{2}
+ M_{C} \| \gamma(\phi)^{p/2} \|_{\mathrm{L}^{2}(\partial \Omega)}^{2}.
$$

\item We show $\gamma( \phi )^{p/2} = \gamma(\phi^{p/2})$ next. Along the subsequence chosen in ii), 
$w_{n}$ converges weakly to $\phi^{p/2}$ in 
$H^{1}(\Omega)$. We use the adjoint trace operator $\gamma^{\ast} \colon \mathrm{L}^{2}(\partial \Omega) \to H^{1}(\Omega)$
with 
$$
\langle \gamma(w_{n}), g \rangle_{\mathrm{L}^{2}(\partial \Omega)} = \langle w_{n}, \gamma^{\ast}(g) \rangle_{H^{1}(\Omega)}
$$
for any $g \in \mathrm{L}^{2}(\partial \Omega)$, to argue that $\gamma(w_{n})$ converges weakly to $\gamma(\phi^{p/2})$
in $\mathrm{L}^{2}(\partial \Omega)$. \\
On the other hand, we use \cite[Theorem A.2]{MaggiVillani2005} once again, similar to our argumentation referring 
$\gamma(v_{n})$, to argue that
$$
\gamma(w_{n}) = \gamma( \phi )(\gamma( \phi ) \wedge n)^{(p-2)/2}
$$
is true. Then $\gamma( \phi )(\gamma( \phi ) \wedge n)^{(p-2)/2} \to \gamma( \phi )^{p/2}$ pointwise on 
$\partial \Omega$ for $n \to \infty$ and
$$
\gamma(w_{n})^{2} = \gamma( \phi )^{2}(\gamma( \phi ) \wedge n)^{(p-2)} \leq \gamma( \phi )^{p} \in \mathrm{L}^{1}(\partial \Omega).
$$ 
Once again we use the dominated convergence theorem to conclude that $\gamma(w_{n})$ converges strongly to 
$\gamma( \phi )^{p/2}$
in $\mathrm{L}^{2}(\partial \Omega)$ which finally implies 
$$
\gamma(\phi^{p/2}) = \gamma( \phi )^{p/2}
$$
by the uniqueness of a weak limit.

\item Combining parts v) and vi), we obtain
\begin{equation}\label{almost_claim}
\alpha c_{p} \| \nabla \phi^{p/2} \|_{\mathrm{L}^2(\Omega)^{d}}^{2} \ \leq \ |\mu| \| \phi^{p/2} \|_{\mathrm{L}^{2}( \Omega)}^{2}
+ M_{C} \| \gamma(\phi^{p/2}) \|_{\mathrm{L}^{2}(\partial \Omega)}^{2}.
\end{equation}
By Lemma \ref{gamma} there exists a constant $k > 0$ such that
$$
\| \gamma(\phi^{p/2}) \|_{\mathrm{L}^{2}( \partial \Omega)}^{2} \ \leq \ \varepsilon  \| \nabla \phi^{p/2} \|_{\mathrm{L}^2(\Omega)^{d}}^{2}
+ k (1+\varepsilon^{-1}) \| \phi^{p/2} \|_{\mathrm{L}^{2}(\Omega)}^{2}
$$ 
is true for every $\varepsilon > 0$. Choosing $\varepsilon = \alpha c_{p}/(2M_{C})$ we rewrite (\ref{almost_claim}) to
$$
 \| \nabla \phi^{p/2} \|_{\mathrm{L}^2(\Omega)^{d}}^{2} \ \leq \ K_{0} (c_{p}^{-1} + c_{p}^{-2}) 
\| \phi^{p/2} \|_{\mathrm{L}^{2}(\Omega)}^{2} \ = \ K_{0} (c_{p}^{-1} + c_{p}^{-2}) 
\| \phi \|_{\mathrm{L}^{p}(\Omega)}^{p}
$$
for a constant $K_{0}$ independent of $p$. Finally, for $p \geq 2$ we conclude that $c_{p}^{-1} \leq p/2$ and therefore
$$
\| \nabla \phi^{p/2} \|_{\mathrm{L}^2(\Omega)^{d}}^{2} \ \leq \ \frac{3}{4} K_{0} p^{2} \| \phi \|_{\mathrm{L}^{p}(\Omega)}^{p}
$$
is true which proves the claim.
\end{enumerate}
\end{proof}

\begin{cor}\label{trace_iteration}
For $p \geq 2$ assume that  
$\phi \in \mathrm{L}^{p}(\Omega)$ and $\gamma(\phi) \in \mathrm{L}^{p}(\partial \Omega)$
are satisfied. Then $\gamma(\phi)$ is contained in $\mathrm{L}^{\kappa p}(\partial \Omega)$.
\end{cor}

\begin{proof} \
\begin{enumerate}[i)]
\item We first establish the continuous embedding
$
\gamma \colon \mathrm H^1(\Omega)\to \mathrm L^{2\kappa}(\partial\Omega).
$
For $d>2$, this follows directly from the Sobolev trace embedding theorem \cite[Theorem A.3]{MaggiVillani2005} 
with $q=2 \in [1,d)$ and
$$
q^{\#} = \frac{2(d-1)}{d-2} = 2\kappa.
$$
For $d=2$, we instead choose $q=8/5 \in [1,2)$. The same theorem then yields a continuous trace operator from 
$\mathrm{W}^{1, 8/5}(\Omega)$ into $\mathrm{L}^{4}(\partial \Omega)$. Since $\Omega$ is bounded, Hölder's inequality 
implies the continuous embedding
$$
H^1(\Omega) \hookrightarrow W^{1,8/5}(\Omega).
$$
Consequently, the desired trace embedding also holds for $d=2$ with $\kappa=2$.
Thus, in either case, there exists a constant $C_{\Omega} > 0$ such that
$$
\| \gamma(u) \|_{\mathrm{L}^{2\kappa}(\partial\Omega)} \leq C_{\Omega} \|u\|_{H^1(\Omega)}
\qquad (u \in H^{1}(\Omega)).
$$
\item Apply this estimate to $u=\phi^{p/2}$, which belongs to $\mathrm H^1(\Omega)$ by Lemma \ref{truncation_lemma}, 
to obtain
$$
\| \gamma(\phi^{p/2}) \|_{\mathrm{L}^{2 \kappa}(\partial \Omega)}^{2} \leq C_{\Omega}^{2} 
\left( \| \phi^{p/2} \|_{\mathrm{L}^{2}( \Omega)}^{2} +   \| \nabla (\phi^{p/2}) \|_{\mathrm{L}^{2}( \Omega)^{d}}^{2}  \right) 
\leq C_{\Omega}^{2} (Kp^{2} + 1) \| \phi \|_{\mathrm{L}^{p}(\Omega)}^{p}.
$$
Finally using $\gamma(\phi^{p/2}) = \gamma(\phi)^{p/2}$ from the proof of 
Lemma \ref{truncation_lemma} gives $\gamma(\phi)^{p/2} \in \mathrm{L}^{2 \kappa}(\partial \Omega)$. So
$\gamma(\phi)$ is contained in $\mathrm{L}^{\kappa p}(\partial \Omega)$.
\end{enumerate}
\end{proof}

\begin{lem}\label{iteration}
For $p \geq 2$ assume that  
$\phi \in \mathrm{L}^{p}(\Omega)$ and $\gamma(\phi) \in \mathrm{L}^{p}(\partial \Omega)$
are satisfied. Then $\phi \in \mathrm{L}^{\kappa p}(\Omega)$ is true and further there exists a 
constant $\tilde{K}> 0$ independent of $p$ with 
$$
\| \phi \|_{\mathrm{L}^{\kappa p}(\Omega)}^{p} \ \leq \ \tilde{K} p^{2} 
\| \phi \|_{\mathrm{L}^{p}(\Omega)}^{p}.
$$
\end{lem}

\begin{proof}
By Lemma \ref{truncation_lemma} we conclude that $\phi^{p/2} \in H^{1}(\Omega)$ is implied with
$$
\left\| \nabla ( \phi^{p/2} ) \right\|_{\mathrm{L}^{2}(\Omega)^{d}}^{2} \ \leq \ Kp^{2} 
\left\| \phi \right\|_{\mathrm{L}^{p}(\Omega)}^{p}.
$$
for a constant $K>0$. We use 
Sobolev embedding theorems for the choice of $\kappa$ to argue that there exists a constant $S>0$ satisfying 
\begin{align*}
\| \phi^{p/2} \|_{\mathrm{L}^{2\kappa}(\Omega)}^{2} & \leq S \| \phi^{p/2} \|_{H^{1}(\Omega)}^{2}
= S \left( \left\| \nabla ( \phi^{p/2} ) \right\|_{\mathrm{L}^{2}(\Omega)^{d}}^{2} + 
\left\| \phi^{p/2} \right\|_{\mathrm{L}^{2}(\Omega)}^{2} \right)  \\
& \leq S \left( Kp^{2} 
\left\| \phi \right\|_{\mathrm{L}^{p}(\Omega)}^{p} + \left\| \phi \right\|_{\mathrm{L}^{p}(\Omega)}^{p}  \right) 
= S(Kp^{2} + 1)  \left\| \phi \right\|_{\mathrm{L}^{p}(\Omega)}^{p}  
\end{align*}
which proves the claim.
\end{proof}

Finally we prove an essential boundedness of $\phi$ via Moser iteration.

\begin{thm}[Moser iteration for $\phi$] \label{iteration_thm} \ \\
Let $\phi \in D( L(A,-C) )$ be the positive eigenfunction of  $L(A,-C)$ from Theorem \ref{mu_eigenvalue} with no 
additional assumptions. Then $\phi \in \mathrm{L}^{\infty}(\Omega)$ is implied.
\end{thm}

\begin{proof}
Set $p_{0} = 2$ and $p_{n+1} = \kappa p_{n}$. Notice that $p_{n} = 2\kappa^{n} \to \infty$
for $n \to \infty$ since $\kappa > 1$. 
\begin{enumerate}[i)]
\item Initially $\phi$ is contained in $\mathrm{L}^{p_{0}}(\Omega)$ with 
$\gamma(\phi) \in \mathrm{L}^{p_{0}}(\partial \Omega)$.
By Lemma \ref{iteration} and Corollary \ref{trace_iteration} we conclude that $\phi$ is contained in 
$\mathrm{L}^{p_{1}}(\Omega)$ with $\gamma(\phi) \in \mathrm{L}^{p_{1}}(\partial \Omega)$. 

\item Iteratively $\phi$ and $\gamma(\phi)$ are contained in 
$\mathrm{L}^{p_{n}}(\Omega)$ with $\mathrm{L}^{p_{n}}(\partial \Omega)$ respectively for any $n \in \N$. 
Furthermore Lemma \ref{iteration} states that
$$
\| \phi \|_{\mathrm{L}^{p_{n}}(\Omega)} \ \leq \ \left( \tilde{K} p_{n-1}^{2} \right)^{1/p_{n-1}} 
\| \phi \|_{\mathrm{L}^{p_{n-1}}(\Omega)} \ \leq \ \| \phi \|_{\mathrm{L}^{2}(\Omega)} 
\prod_{j=0}^{n-1} \left( \tilde{K} p_{j}^{2} \right)^{1/p_{j}}.
$$

\item Notice that $\prod_{j=0}^{n-1} \left( \tilde{K} p_{j}^{2} \right)^{1/p_{j}}$ converges for $n \to \infty$ since 
$$
\sum_{j=0}^{\infty} \frac{\ln(\tilde{K}) + 2 \ln(p_{j}) }{p_{j}} = \frac{1}{2} \left( \ln(\tilde{K}) + 2 \ln(2) \right) 
\sum_{j=0}^{\infty} \kappa^{-j} + \ln (\kappa) \sum_{j=0}^{\infty} j \kappa^{-j} < \infty
$$
is true where we used $p_{j} = 2 \kappa^{j}$ and the ratio test for the convergence of a series to justify
the convergence of $\sum_{j=0}^{\infty} j \kappa^{-j}$. 
Therefore there exists a constant $M > 0$ independent of $n \in \N$ such that
$$
\| \phi \|_{\mathrm{L}^{p_{n}}(\Omega)} \ \leq \ M  \| \phi \|_{\mathrm{L}^{2}(\Omega)}.
$$

\item Now choose $a > M  \| \phi \|_{\mathrm{L}^{2}(\Omega)}$ and define a set $A$ by
$A = \left\{  x \in \Omega \ : \ \phi(x) > a \right\}$.
Then
$$
\left| A \right| = \int_{A} {\bf 1} \d x \leq a^{-p_{n}} \int_{A} \phi^{p_{n}} \d x 
\leq  a^{-p_{n}}  \| \phi \|_{\mathrm{L}^{p_{n}}(\Omega)}^{p_{n}}
\leq \left( \frac{M \| \phi \|_{\mathrm{L}^{2}(\Omega)}}{a} \right)^{p_{n}} \to 0
$$
is true for $n \to \infty$. Hence $A$ is a Lebesgue null set and therefore 
$$
0 \leq \phi \leq M  \| \phi \|_{\mathrm{L}^{2}(\Omega)}
$$
is true almost everywhere in $\Omega$.
\end{enumerate}
\end{proof}

\subsection{Lower bound of $\phi$}

We introduce the mean-value projection $P \colon \mathrm{L}^{2}(\Omega) \to \mathrm{L}^{2}(\Omega)$ defined as
\begin{equation}\label{definition_P}
Pu \ = \ \frac{1}{|\Omega|} \langle u, {\bf 1} \rangle_{\mathrm{L}^{2}(\Omega)} {\bf 1} \ = \ 
\frac{1}{|\Omega|} \left( \int_{\Omega} u \d x \right) {\bf 1}
\end{equation}
and we use the Neumann semigroup $( \mathrm{e}^{-tL(A,0)} )_{t \geq 0}$ in 
$\mathrm{L}^{2}(\Omega)$. Our main arguments are:
\begin{enumerate}
\item A semigroup domination
\begin{equation}\label{Neumann_comparison_inequ}
0 \ \leq \ \mathrm{e}^{-tL(A,0)} \ \leq \ \mathrm{e}^{-tL(A,-C)}
\end{equation}
which is implied by Lemma \ref{inequ_semigroup_B} for $B=0$.

\item We use \cite[Theorem 10.4.1]{Arendt06} to conclude 
$$
\left\| \mathrm{e}^{-tL(A,0)}  - P \right\|_{\mathrm{L}^{2} \to \mathrm{L}^{2}} \ \to \ 0 \ \text{for} \ t \to \infty.
$$
\item An ultracontractivity of the Neumann semigroup $( \mathrm{e}^{-tL(A,0)} )_{t \geq 0}$ in 
$\mathrm{L}^{2}(\Omega)$.\\
\end{enumerate}
First, we focus on the asymptotic behaviour of $( \mathrm{e}^{-tL(A,0)} )_{t \geq 0}$ in 
$\mathcal{L} \left(\mathrm{L}^{2}(\Omega) \right)$.\\

\begin{lem}\label{Neumann_asymptotic}
The Neumann semigroup converges in operator norm to the
mean-value projection $P$, that is,
$$
\left\| \mathrm{e}^{-tL(A,0)}  - P \right\|_{\mathrm{L}^{2} \to \mathrm{L}^{2}} \ \to \ 0 \ (t \to \infty).
$$
\end{lem}

\begin{proof}
We verify the assumptions of \cite[Theorem 10.4.1]{Arendt06}.
\begin{enumerate}[i)]
\item The Neumann semigroup is positive and irreducible by \cite[Theorem 11.2.1]{Arendt06} 
since $\Omega$ is connected and the form domain is $H^1(\Omega)$.

\item The shifted form
$$
b(A,0)(u,v) = a(A,0)(u,v) +\langle u,v \rangle_{\mathrm{L}^2(\Omega)}
$$
is coercive. Hence $-(L(A,0)+I)$ generates a holomorphic semigroup
by \cite[Theorem 7.1.5]{Arendt06} . Consequently,
$-L(A,0)$ also generates a holomorphic semigroup.

\item The resolvents of $L(A,0)$ are compact.

\item Also $L(A,0) {\bf 1} = 0$ as well as 
$L(A,0)^{\ast} {\bf 1}  = L(A^{T},0) {\bf 1}  = 0$ are both true. 
\end{enumerate}

It remains to determine the spectral bound of the generator. 
Compactness of the resolvents 
implies that every spectral value of $L(A,0)$ is an eigenvalue. If $L(A,0)u = \lambda u$ and $u \neq 0$ then accretivity gives
$$
\Re \lambda \|u\|_{\mathrm{L}^{2}(\Omega)}^{2} = \Re a(A,0)(u,u) \geq 0.
$$
Thus $\inf \{ \Re \lambda : \lambda \in \sigma(L(A,0)) \} \ \geq \ 0$. Since $L(A,0){\bf 1} = 0$, equality holds. Consequently,
\begin{align*}
s(-L(A,0)) & = \sup \{ \Re \mu \ : \ \mu \in \sigma(-L(A,0)) \} = \sup \{ -\Re \lambda \ : \ \lambda \in \sigma(L(A,0)) \} \\
& = - \inf \{ \Re \lambda \ : \ \lambda \in \sigma(L(A,0)) \} = 0.
\end{align*}
All necessary assumptions are shown. The claim is implied by \cite[Theorem 10.4.1]{Arendt06}. 
\end{proof}

Next, we prove the ultracontractivity of $( \mathrm{e}^{-tL(A,0)} )_{t \geq 0}$ in $\mathrm{L}^{2}(\Omega)$.

\begin{lem}\label{Neumann_ultracontractivity}
For every $t > 0$ the operator
$\mathrm{e}^{-tL(A,0)} \colon \mathrm{L}^{2}(\Omega) \to \mathrm{L}^{\infty}(\Omega)$
is bounded. More precisely, there exists $c > 0$ such that
$$
\left\| \mathrm{e}^{-tL(A,0)} \right\|_{\mathrm{L}^{2} \to \mathrm{L}^{\infty}} \ \leq \ c\mathrm{e}^{t}t^{-d/4}
$$
is true for every $t > 0$.
\end{lem}

\begin{proof}
The shifted form
$$
b(A,0)(u,v) = a(A,0)(u,v) + \langle u, v \rangle_{\mathrm{L}^{2}(\Omega)}
$$
with $u,v \in D(b(A,0)) = H^{1}(\Omega)$ is coercive and its associated semigroup is 
$S(t) = \mathrm{e}^{-t}\mathrm{e}^{-tL(A,0)}$.
Since $\Omega$ is a bounded Lipschitz domain, $H^{1}(\Omega)$ satisfies the Nash inequality of dimension $d$.
Moreover, the semigroup associated with $b(A,0)$ and its adjoint are submarkovian. Hence, \cite[Theorem 12.3.2]{Arendt06}
gives
$$
\left\| S(t) \right\|_{\mathrm{L}^{2} \to \mathrm{L}^{\infty}} \ \leq \ c t^{-d/4}.
$$
\end{proof}

\begin{lem}\label{Neumann_projection}
For every time $t \geq 0$ we have $\mathrm{e}^{-tL(A,0)}P = P$
in $\mathcal{L} \left(\mathrm{L}^{2}(\Omega) \right)$.
\end{lem}

\begin{proof}
Let $t \geq 0$ be arbitrary but fixed. Using Lemma \ref{1_Neumann_eigenvalue} we see that ${\bf 1}$ is an eigenfunction
of $L(A,0)$ to the eigenvalue $0$. So 
$\mathrm{e}^{-tL(A,0)}{\bf 1} = {\bf 1}$
holds almost everywhere in $\Omega$. For every $u \in \mathrm{L}^{2}(\Omega)$ we obtain
$$
\mathrm{e}^{-tL(A,0)} Pu \ = \ \frac{1}{|\Omega|} \langle u, {\bf 1} \rangle_{\mathrm{L}^{2}(\Omega)} \mathrm{e}^{-tL(A,0)} {\bf 1}
= \frac{1}{|\Omega|} \langle u, {\bf 1} \rangle_{\mathrm{L}^{2}(\Omega)} {\bf 1} = Pu.
$$
\end{proof}

\begin{thm}[Positive lower bound of $\phi$]\label{lower_bound_phi} \ \\
There exists a constant $0 < \delta$ such that 
$\delta \leq \phi$ holds pointwise almost everywhere in $\Omega$.
\end{thm}

\begin{proof}
\begin{enumerate}[i)]
\item Let $s_{0} > 0$ be arbitrary but fixed. Using Lemma \ref{Neumann_projection} we conclude
$$
\mathrm{e}^{-tL(A,0)} - P = \mathrm{e}^{-s_{0}L(A,0)} \left( \mathrm{e}^{-(t-s_{0})L(A,0)} - P \right)
$$
for any $t \geq s_{0}$. Using Lemma \ref{Neumann_ultracontractivity} we argue that
\begin{align*}
P\phi - \mathrm{e}^{-tL(A,0)}\phi & \leq \left| \mathrm{e}^{-tL(A,0)} \phi - P \phi \right| \\
& \leq \left\|  \mathrm{e}^{-s_{0}L(A,0)} \right\|_{\mathrm{L}^{2} \to \mathrm{L}^{\infty}} 
\left\|  \mathrm{e}^{-(t-s_{0})L(A,0)} - P \right\|_{\mathrm{L}^{2} \to \mathrm{L}^{2}} \| \phi \|_{\mathrm{L}^{2}(\Omega)}
\end{align*}
holds almost everywhere in $\Omega$ for every $t \geq s_{0}$.

\item We define
$
m_{\phi} =  \frac{1}{|\Omega|} \left( \int_{\Omega} \phi \d x \right) > 0
$
such that $P \phi = m_{\phi} {\bf 1}$.

\item By  Lemma \ref{Neumann_asymptotic} we choose $t_{0} = t_{0}(\phi) > s_{0}$ sufficiently large such that
$$
\left\|  \mathrm{e}^{-(t_{0} - s_{0})L(A,0)} - P \right\|_{\mathrm{L}^{2} \to \mathrm{L}^{2}} <
\left\|  \mathrm{e}^{-s_{0}L(A,0)} \right\|_{\mathrm{L}^{2} \to \mathrm{L}^{\infty}}^{-1}\| \phi \|_{\mathrm{L}^{2}(\Omega)}^{-1}
\frac{m_{\phi} }{2}.
$$
Thus i) implies
$$
\frac{m_{\phi} }{2} {\bf 1} \ \leq \ \mathrm{e}^{-t_{0}L(A,0)}\phi \ \leq \ \mathrm{e}^{-t_{0}L(A,-C)}\phi = \mathrm{e}^{-t_{0}\mu}\phi
$$
almost everywhere in $\Omega$ by \eqref{Neumann_comparison_inequ}.

\item We define $\delta = \mathrm{e}^{t_{0}\mu} m_{\phi}/2 > 0$.
\end{enumerate}
\end{proof}




\section*{Statements and Declarations}

\textbf{Funding}\\
The author received no specific funding for this work.\\
\ \\
\textbf{Competing interests}\\
The author has no competing interests to declare.\\
\ \\
\textbf{Declaration of generative AI and AI-assisted technologies}\\
During the preparation of this work, the author used ChatGPT (OpenAI) to assist in discussing mathematical arguments, reviewing proofs, structuring the manuscript, identifying relevant literature, and improving the clarity and readability of the text. The author critically reviewed and revised the output and takes full responsibility for the content of the published article.

\bibliography{references}
\bibliographystyle{plain}

\end{document}